\documentclass[12pt,dvipdfmx]{article}

\usepackage{amsfonts}
\usepackage{amsmath}
\usepackage{amssymb}
\usepackage{amsthm}
\usepackage{natbib}

\newcommand{\Arg}{{\rm Arg}}
\newcommand{\calD}{{\cal D}}
\newcommand{\floor}[1]{\lfloor #1 \rfloor}
\newcommand{\floorceil}[1]{\lfloor #1 \rceil}
\newcommand{\set}[1]{\{ #1 \}}

\newcommand{\rmi}{{\rm i}}
\newcommand{\cx}{{\mathbb C}}
\newcommand{\real}{{\mathbb R}}
\newcommand{\zahl}{{\mathbb Z}}
\newcommand{\incircle}{{\rm incircle}}
\newcommand{\hatz}{\hat{z}}
\newcommand{\hatx}{\hat{x}}
\newcommand{\haty}{\hat{y}}

\newcommand{\sol}{{\rm sol}}

\newcommand{\imaginary}{{\rmi}}

\newcommand{\Q}{{\mathbb Q}}
\newcommand{\rat}{{\mathbb Q}}

\newcommand{\low}{{\rm low}}
\newcommand{\high}{{\rm high}}
\newcommand{\perturb}{{\rm ptb}}

\newcommand{\gb}{{\rm gb}} %
\newcommand{\rb}{{\rm rb}} %
\newcommand{\rc}{{\rm rc}} %
\newcommand{\parastichy}{{\rm par}}

\newcommand{\existence}{{\rm ex}}
\newcommand{\DT}{{\rm DT}}
\newcommand{\GB}{{\rm GB}}
\newcommand{\NNG}{{\rm NNG}}

\usepackage{color}

\usepackage{graphicx}

\usepackage{authblk}

\newtheorem{theorem}{Theorem}
\newtheorem{corollary}[theorem]{Corollary}

\newtheorem{lemma}[theorem]{Lemma}
\newtheorem{proposition}[theorem]{Proposition}

\begin{document}

\title{Grain boundaries in parabolic spiral lattices}

\author[1]{Takamichi Sushida}
\author[2,*]{Yoshikazu Yamagishi}
\affil[1]{\small Faculty of Informatics, The University of Fukuchiyama, Japan.
}
\affil[2]{\small 
{Faculty of Advanced Science and Technology}, Ryukoku University, Japan. 
}
\affil[*]{Corresponding author: \texttt{yg@rins.ryukoku.ac.jp}}

\maketitle

\begin{abstract}

Grain boundaries are annular patterns observed in the parastichy transition of spiral phyllotaxis.
This paper examines two definitions of grain boundaries in parabolic spiral lattices based on Voronoi tessellations and nearest-neighbor graphs.
First, we rigorously prove that the Richards formula approximates the location of the Voronoi grain boundary 
in the Archimedean spiral lattice with a general radial exponent, which contains the parabolic spiral lattice.
By using the Richards formula, we show that 
when the divergence angle is an irrational number equivalent to the golden ratio,
the shape of the Delaunay quadrilateral is close to a square. 
Next, we show that a parastichy number in the nearest neighbor graph is a best approximation of the divergence angle.
Finally, we give numerical experiments showing that the Voronoi grain boundary is close to the nearest neighbor grain boundary
in the parabolic spiral lattice with the golden angle.
\end{abstract}

\section{Introduction}
Plant organs such as leaves and seeds form geometric spiral patterns, which have long been studied interdisciplinarily in the field of phyllotaxis \citep{Jean1994}.
According to numerous botanical observations, 
the number of visible spirals observed in the majority of plants, such as {\it Helianthus} (sunflower), corresponds to 
a Fibonacci number ($1$, $2$, $3$, $5$, $8$, $13$, $21$, $\cdots$).
Moreover, it is well known in those plants that the divergence angle, defined as the angle between consecutive plant organs, is the golden angle $2\pi (2-\tau)$, 
which is approximately about $137.5$ degrees, 
where $\tau = (1 + \sqrt{5})/2$ is the golden ratio, 
and Fibonacci numbers appear in the numerators and denominators of the principal convergents obtained by the continued fraction expansion of $\tau$.
Additionally, minority cases have been reported, such as plants whose number of visible spirals follows 
a Lucas number ($1$, $3$, $4$, $7$, $11$, $18$, $29$, $\cdots$) or exhibit rotational symmetry.
In the field of phyllotaxis, visible spirals are called parastichies, 
and a phenomenon in which the number of parastichies increases during plant development is called the parastichy transition or the rising phyllotaxis.

What kind of cellular mechanisms drive the formation of beautiful geometric spiral patterns which are typically characterized by the golden ratio and Fibonacci numbers?
In recent years, coupled with the progress of the mathematical analysis of differential equations and numerical computational techniques for multicellular morphogenesis, 
various approaches have been developed to address the above problem in phyllotaxis, 
by proposing mathematical models and utilizing numerical computations to elucidate the formation of spiral patterns in plant morphogenesis 
\citep{Smith2006, zhang2021phyllotactic, prusinkiewicz2022phyllotaxis}.

On the other hand, geometrical studies aim to elucidate the mathematical structure underlying spiral phyllotaxis,  
which is characterized by the golden ratio and Fibonacci numbers,
originated in the first half of the 19th century,  notably through pioneering works, 
such as the Bravais brothers' investigation of linear lattices and continued fraction approximations \citep{Bravais1837}.
In particular, disk packings of the logarithmic spiral lattice, investigated by \citet{church1904relation} and \citet{vanIterson1907}, 
was studied as a simple geometric framework that explains the parastichy transition.
Subsequently, we organized mathematical theories of bifurcation processes and the graph duality of bifurcation diagrams for parastichy numbers, 
which are defined in disk packings and Voronoi tessellations of the logarithmic spiral lattice \citep{Yamagishi2015, Yamagishi2017, Sushida2017_DGD}.
Furthermore, disk packings and Voronoi tessellations of the logarithmic spiral lattice with rotational symmetry were comprehensively organized \citep{Uezono2023}.
However, due to the transitive action of similarity transformations on the punctured plane, which is defined as a plane with the origin is removed, 
it cannot describe parastichy transitions within a single spiral phyllotactic pattern, 
which is reported by \citet[Figure 7]{zhang2021phyllotactic}.
Actually, it has been demonstrated that annular patterns composed of heptagons and pentagons appear at sites where parastichies bifurcate, 
in the Voronoi tessellation by using florets in a daisy \citep[Figure 2]{Rothen1989II}.
It was also shown as a result of data analysis that the seeds are approximately the same size and shape \citep{Hotton2006}.

\begin{figure}
\centering
\includegraphics[width=13cm]{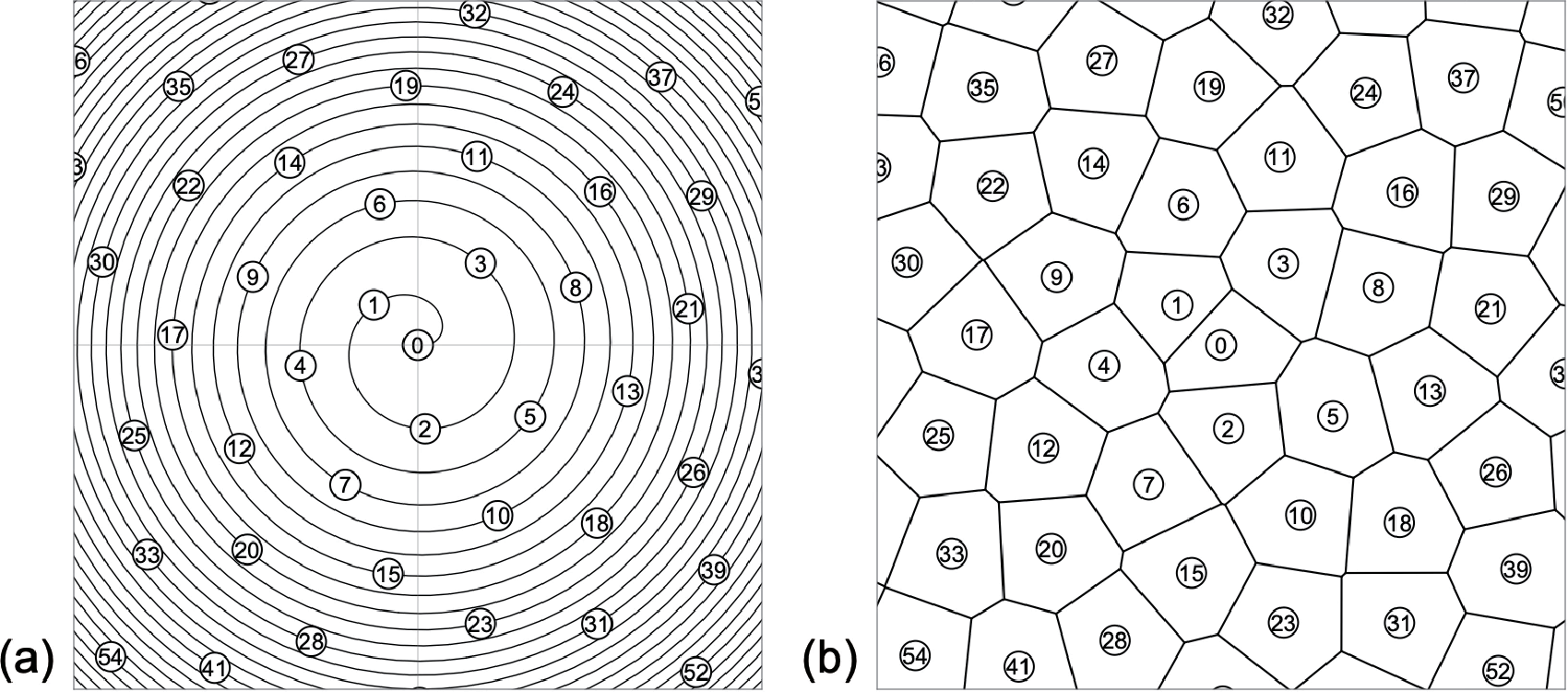}
\caption{
(a) A parabolic spiral lattice $P(\theta)$ with the divergence angle $\theta = 2 - \tau$.
A disk with the number $k$ indicates the position of the $k$-th element of the spiral lattice $P(\theta)$.
The solid line indicates a parabolic spiral.
(b) Voronoi tessellation of the spiral lattice $P(\theta)$ in panel (a).
}
\label{Figure_1_1}
\end{figure}

In the middle of the 20th century, 
as one of the ideal spiral lattices for discussing spiral phyllotaxis, 
the parabolic spiral lattice with the divergence angle $\theta \in \real$ was proposed by \citet{Richards1948},
which is defined by
\begin{equation}
P(\theta) = 
\left\{
\left(
\sqrt{k} \cos(2\pi k \theta)), \sqrt{k} \sin(2\pi k \theta))
\right) 
\mid
k = 0,1,2,\cdots
\right\}.
\label{parabolic_spiral_lattice_P}
\end{equation}
Note that the spiral lattice $P(\theta)$ is also known as the Fermat spiral lattice or the Vogel spiral lattice \citep{Vogel1979}.
Figure \ref{Figure_1_1}(a) shows an example of $P(\theta)$ with the divergence angle $\theta = 2 - \tau$.
Figure \ref{Figure_1_1}(b) shows a Voronoi tessellation of $P(\theta)$ shown in Figure \ref{Figure_1_1}(a).
As one of the geometric properties of the Voronoi tessellation of $P(\theta)$,
it was pointed out in \citep{Sadoc2012} that the Voronoi cells have almost the same area,
and this geometric property was rigorously proved \citep{Yamagishi2021}.

\begin{figure}
\centering
\includegraphics[width=13cm]{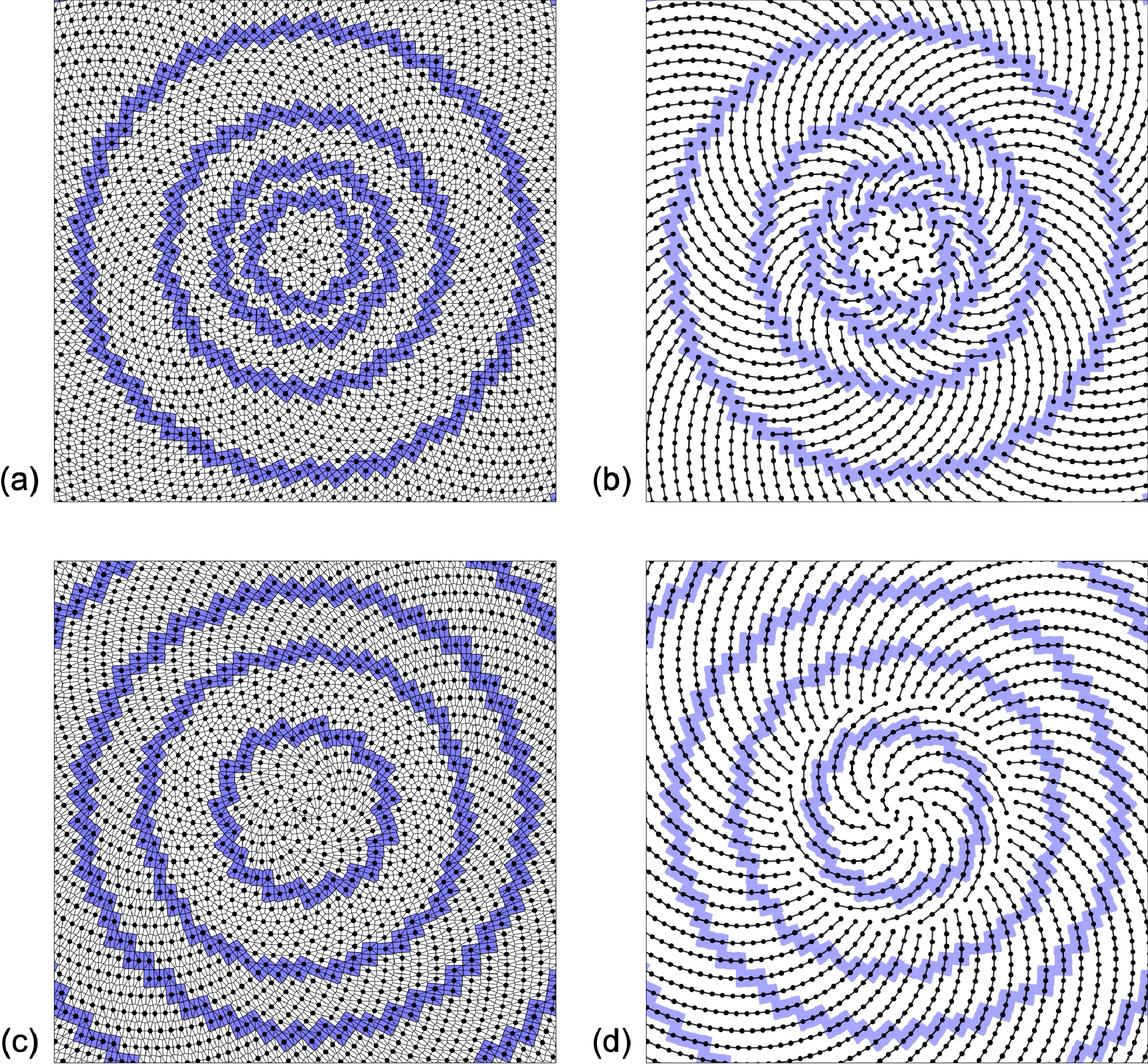}
\caption{
(a) Voronoi tessellation and Delaunay triangulation of 
$P(\tau)$.
Blue Voronoi cells indicate the grain boundaries. 
(b) The nearest neighbor graph for $P(\tau)$ 
with the blue Voronoi grain boundaries as in panel (a).
The nearest neighbor grain boundary 
(the endpoints of the reticular lines) differs slightly from
the Voronoi grain boundary.
(c) Voronoi tessellation and Delaunay triangulation of 
{$P(\sqrt{3})$.
(d) The nearest neighbor graph for $P(\sqrt{3})$
with the blue Voronoi grain boundaries.
The nearest neighbor grain boundary differs significantly from the
Voronoi grain boundary.}
}
\label{Figure_1}
\end{figure}

In the latter half of the 20th century, 
numerical results of Voronoi tessellations of the parabolic spiral lattice $P(\theta)$ 
showed that during the bifurcation process of Voronoi parastichy numbers, which are defined by adjacent Voronoi cells, 
annular patterns composed of heptagons and pentagons appear \citep{Rivier1984}.
Adopting terms from crystallography, \citet{Rivier1984} introduced two definitions in which a domain with a fixed set of three parastichy numbers is called a {\it grain}, 
and its boundary, appearing as an annular pattern, is called a {\it grain boundary}.
It was also reported in \citet[Figure 8]{Sadoc2012} that in a grain boundary composed of Voronoi cells of elements with sufficiently large indices in the spiral lattice $P(\theta)$, 
it seems that the quadrilateral formed by two adjacent Delaunay triangles constitutes a square.
Figures \ref{Figure_1}(a) and (c) show two examples of the Voronoi tessellation and the Delaunay triangulation of the spiral lattice $P(\theta)$ 
with the divergence angles $\theta=\tau$ and $\theta = \sqrt{3}$, respectively,
where the Delaunay triangulation is the dual of the corresponding Voronoi tessellation.
Comparing the above two figures, 
we can observe that two adjacent Delaunay triangles on Voronoi grain boundaries, as shown in Figure \ref{Figure_1}(a), form squares, 
whereas in Figure \ref{Figure_1}(c), they form non-square rectangles.

Next, we consider another definition of the grain and the grain boundary based on the nearest neighbor graph \citep{Eppstein1997}, 
which is a subgraph of the Delaunay triangulation.
\citet{Sadoc2012} studied a class of subgraphs of the Delaunay triangulation that are relevant to the nearest neighbor graph and named them reticular lines. 
We also refer to a connected component of the nearest neighbor graph as a reticular line.
Figures \ref{Figure_1}(b) and (d) show two examples of the nearest neighbor graph of the spiral lattice $P(\theta)$ 
with the divergence angles $\theta=\tau$ and $\theta = \sqrt{3}$, respectively.
Here, 
we call a grain boundary in the Voronoi tessellation the Voronoi grain boundary and 
an annular pattern composed of the endpoints of the reticular lines in the nearest neighbor graph the nearest neighbor grain boundary,
respectively.
When the divergence angle is $\theta=\tau$, 
the nearest neighbor grain boundary is close to the Voronoi grain boundary (Figure \ref{Figure_1}(b)). 
However, 
when the divergence angle is $\theta = \sqrt{3}$, 
the nearest neighbor grain boundary may differ from the Voronoi grain boundary (Figure \ref{Figure_1}(d)).
According to botanical observations shown in \citep[Section 7]{Jean1994}, 
the number of parastichies in spiral phyllotactic patterns follows Fibonacci-like numbers.
Therefore, it can be inferred that natural plants do not have divergence angles, such as $\theta = \sqrt{3}$.

Based on the above, the geometrical study of spiral phyllotaxis aims to systematically organize the comprehensive theory of spiral lattices, 
including those unnatural structures not adopted by plants, 
to mathematically elucidate the properties that characterize natural patterns.
In this paper, we present a detailed mathematical discussion on geometric properties 
of the parabolic spiral lattices with respect to the Voronoi tessellation and the nearest neighbor graph. 
In Section 2, we review some fundamental properties of continued fractions and rational approximations. 
In Section 3, we introduce the Archimedean spiral lattice with a general radial exponent and show local deformations of Voronoi cells by a continuous parameter.
In Section 4, we define a 
local parastichy fraction pair
in the general Archimedean spiral lattice using the Voronoi tessellation and the Delaunay triangulation. 
In Section 5, we provide a rigorous proof of the Richards formula, which approximates the position of the Voronoi grain boundary.
In Section 6, we define the Voronoi grain boundary. 
In Section 7, we show the shape limit of the Delaunay quadrilaterals. 
In Section 8, we consider the nearest neighbor graph. 
In particular, for parabolic spiral lattices, it is shown that a nearest neighbor parastichy number,
which is defined in the nearest neighbor graph, is a best approximation of the divergence angle $\theta$.
In Section 9, we define the grain and the grain boundary in the nearest neighbor graph and present numerical experiments.
In Section 10, we summarize our results and future perspectives.

\section{Continued fractions and rational approximations}
The relationship between parastichy numbers and continued fraction approximations of the divergence angle 
constitutes a fundamental property for classifying spiral phyllotaxis.
In the first half of this section, we review basic properties of continued fractions and rational approximations 
in number theory \citep{Khinchin1964, Hardy2008, Aigner2013}. 
In the second half, we recall best approximations and present two lemmas to prepare for the rigorous proof in Section 4.

\subsection{Farey interval}
We use the notation $[p, q]$ 
to represent a line segment with endpoints $p$ and $q$. 
This notation is similar to that used for a closed interval. 
For simplicity, a closed interval $[p,q]$ is sometimes represented by its endpoints 
in reverse order: $[q, p]$.

An interval $[a/m,b/n]$ with endpoints $a/m$ and $b/n$ is called a Farey interval if $mb-na=\pm1$,
and the pair of these fractions $a/m$, $b/n$ is called a Farey pair.
We also define the Farey sum for a Farey pair $(a/m, b/n)$ as $(a+b)/(m+n)$.
If an interval $[a/m, b/n]$ is a Farey interval, 
then we have $(a+b)/(m+n) \in [a/m, b/n]$.
Moreover, $[a/m, (a+b)/(m+n)]$ and $[(a+b)/(m+n), b/n]$ are also Farey intervals.

Next, we prepare the notation for the integer and rounded integer parts of $\theta \in \real$.
The integer part (floor) of $\theta \in \real$ is defined by $\floor{\theta} = \max\set{j \in \zahl \mid j \leq \theta}$. 
The rounded integer of $\theta$ is defined by $\floorceil{\theta} = \floor{\theta+1/2}$. 
In particular, $-1/2 \leq \theta - \floorceil{\theta} \leq 1/2$ holds.
If $\theta \in [a/m, b/n]$ and $mb-na=1$ for two integers $m,n \geq 3$,
then $a = \floorceil{m\theta}$ and $b=\floorceil{n\theta}$ hold. 

\subsection{Principal and intermediate convergents}
Here, we recall the principal and intermediate convergents in the regular continued fraction expansion for $\theta \in \real$.
To describe the regular continued fraction expansion, 
we use the action of the unimodular group on $\real$.
The unimodular group is given by 
\[
GL(2,\zahl) = \left\{ 
\begin{pmatrix} a & b \\ c & d \end{pmatrix} \mid a,b,c,d\in \zahl, ad-bc=\pm1
\right\},
\]
and the action of $GL(2,\zahl)$ on $\real$ is defined by
\[  
\begin{pmatrix} a & b \\ c & d \end{pmatrix} x = \frac{ax+b}{cx+d}
\]
for $x \in \real$.
In particular, 
we have $B(Ax) = (BA)x$ for $A,B \in GL(2,\zahl)$.
Let $\theta_0 = \theta \in \real$.
Then, by using the recurrence relation
\begin{align*}
\theta_j 
= \begin{pmatrix} a_j & 1 \\ 1 & 0 \end{pmatrix} \theta_{j+1} 
= a_j + \frac{1}{\theta_{j+1}}
\ (j\ge0),
\end{align*}
the regular continued fraction expansion for $\theta_0$ can be described as
\[
\theta_0 = 
\begin{pmatrix} a_0 & 1 \\ 1 & 0 \end{pmatrix}
\begin{pmatrix} a_1 & 1 \\ 1 & 0 \end{pmatrix}
\begin{pmatrix} a_2 & 1 \\ 1 & 0 \end{pmatrix}
\cdots 
\begin{pmatrix} a_j & 1 \\ 1 & 0 \end{pmatrix}
\theta_{j+1},
\]
where $a_j = \floor{\theta_j}$ is called a partial quotient and $\theta_j$ is called the $j$-th total quotient.
Note that $\theta_{j+1}$ is not defined when $a_j=\theta_j$.
In particular, we use the following notation for representing the regular continued fraction expansion.
\[
\theta_0 = [a_0; a_1,a_2,\cdots, a_{j}, \theta_j].
\]
Next, we define $p_j$ and $q_j$ for representing the principal convergent as follows.
\[  
\begin{pmatrix} p_0 & p_{-1} \\ q_0 & q_{-1} \end{pmatrix} = \begin{pmatrix} a_0 & 1 \\ 1 & 0 \end{pmatrix},
\]
\[
\begin{pmatrix} p_{j+1} & p_j \\ q_{j+1} & q_j \end{pmatrix}
= \begin{pmatrix} p_j & p_{j-1} \\ q_j & q_{j-1} \end{pmatrix}
\begin{pmatrix} a_{j+1} & 1 \\ 1 & 0 \end{pmatrix}
\ (j\ge0).
\]
Using the above matrix, 
$\theta$ can also be described as 
\[ 
\theta_0 = \begin{pmatrix} p_j & p_{j-1} \\ q_j & q_{j-1} \end{pmatrix} \theta_{j+1}.
\]
The finite continued fraction 
\[ 
\frac{p_j}{q_j} = [a_0; a_1,\dots, a_j].
\]
is called the $j$-th principal convergent of $\theta$.
Note that a rational number has two continued fraction expansions
$ [a_0; a_1, \dots, a_j+1] = [a_0; a_1, \dots, a_j, 1]$.
Let
\[
\begin{pmatrix} p_{j,k} & p_j \\ q_{j,k} & q_j \end{pmatrix} = \begin{pmatrix} p_j & p_{j-1} \\ q_j & q_{j-1} \end{pmatrix}
\begin{pmatrix} k & 1 \\ 1 & 0 \end{pmatrix}
\ (0 \le k \le a_{j+1}).
\]
The fraction 
\[
\frac{p_{j,k}}{q_{j,k}} = [a_0; a_1,\dots, a_j, k]
\ (0 < k < a_{j+1})
\] 
is called an intermediate convergent of $\theta$,
which is between the $(j-1)$-th principal convergent and the $(j+1)$-th principal convergents.
Moreover, 
we have 
\[ 
\det\begin{pmatrix} p_{j+1} & p_{j} \\ q_{j+1} & q_{j} \end{pmatrix}
= \det \begin{pmatrix} p_{j,k} & p_j \\ q_{j,k} & q_j \end{pmatrix}
= (-1)^j.
\]
Therefore, 
we can obtain the following properties. 
\[ 
\frac{p_{j+1}}{q_{j+1}} - \frac{p_j}{q_j} = \frac{(-1)^j}{q_{j+1}q_j},
\]
\[
\frac{p_{j,k}}{q_{j,k}} - \frac{p_j}{q_j} = \frac{(-1)^j}{q_{j,k}q_j} ,
\]
\begin{align}
\label{35}
\theta - \frac{p_j}{q_j} 
= \frac{p_j\theta_{j+1} + p_{j-1}}{q_j\theta_{j+1}+q_{j-1}} - \frac{p_j}{q_j} 
= \frac{(-1)^j}{(\theta_{j+1}q_j+q_{j-1})q_j},
\end{align}
\begin{align*}
\theta - \frac{p_{j,k}}{q_{j,k}} 
= \frac{p_j\theta_{j+1} + p_{j-1}}{q_j\theta_{j+1}+q_{j-1}} - \frac{p_j k + p_{j-1}}{q_j k + q_{j-1}} 
= \frac{(-1)^{j-1}(\theta_{j+1}-k)}{(q_j\theta_{j+1}+q_{j-1})q_{j,k}}.
\end{align*}
Since
\[
\frac{p_{j,k+1}}{q_{j,k+1}} = \frac{p_j + p_{j,k}}{q_j + q_{j,k}}
\]
is a Farey sum, we have
\[ 
\theta \in \left[ \frac{p_j}{q_j}, \frac{p_{j+1}}{q_{j+1}} \right]
\subset \left[ \frac{p_j}{q_j}, \frac{p_{j,k}}{q_{j,k}} \right] 
\subset \left[ \frac{p_j}{q_j}, \frac{p_{j-1}}{q_{j-1}} \right]
\ (0 < k < a_{j+1}).
\]

The golden ratio $\tau = (1+\sqrt{5})/2$, which is intimately related to phyllotactic patterns, 
is a root of the quadratic polynomial $x^2-x-1$ with integer coefficients.
A root of a quadratic polynomial with integer coefficients, such as the golden ratio $\tau$, 
is called a quadratic irrational number.
In particular, 
it has a periodic continued fraction 
\[
\theta = [a_0; a_1, \dots, a_{j_0-1}, \overline{a_{j_0}, \dots, a_{j_0+k-1}}],
\]
where there exists $k>0$ such that $a_{j+k}=a_j$ for all $j\ge j_0$.
Conversely, a periodic continued fraction represents a quadratic irrational number.

As an example of the regular continued fraction expansion and convergents for $\theta = \sqrt{3}$.
Since $\sqrt{3}$ is a quadratic irrational number, it can be expanded as a periodic continued fraction.
By using the above recurrence relation of $\theta_j$, we obtain 
a periodic continued fraction 
\[
\sqrt{3} = [1; 1,2,1,2,1,2\cdots] = [1; \overline{1,2}].
\]
Therefore, principal and intermediate convergents are given as 
\[
\frac{1}{1}
< \left(\frac{3}{2}\right)
< \frac{5}{3}
< \left(\frac{12}{7}\right)
< \frac{19}{11}
< \cdots
<
\sqrt{3}
< \cdots
< \frac{7}{4}
< \frac{2}{1},
\]
where note that 
fractions denoted by the round brackets 
indicate the intermediate convergents.

\subsection{Best approximations and badly approximable numbers}
Here, we recall best approximations and related properties \citep{Uezono2023}.
A fraction $p/q$ is called a best approximation (of the second kind) to $x \in \real$
if $|qx-p| \le |q'x-p'|$ for all $p'/q'$ with $0<q'\le q$.
A fraction $p/q<x$ is a one-sided best approximation to $x$
if $|qx-p| \le |q'x-p'|$
for all $p'/q'<x$ with $0<q'\le q$.
A one-sided best approximation $p/q>x$ can be defined similarly.

A fraction $p/q$ is a best approximation to $x$ 
if and only if $p/q$ is a principal convergent of $x$.
Also, a fraction $p/q$ is a one-sided best approximation to $x$ 
if and only if $p/q$ is a principal or an intermediate convergent of $x$.
It follows from the above that if an interval $[a/m, b/n]$ $(m > n)$ is a Farey interval containing $x$, then $b/n$ is a principal convergent of $x$, 
and $a/m$ is a principal or an intermediate convergent of $x$.

\begin{lemma}
\label{42}
Let $[a/m,b/n]$ be a Farey interval containing $\theta$,
and suppose that $|m\theta-a|\ge|n\theta-b|$.  
Then $|n\theta-b|\le1/(m+n)$.
\end{lemma}
\begin{proof}
We may assume that $a/m < \theta < b/n$.
Let $f(x) = mx-a$, $g(x)=b-nx$.
Then $f((a+b)/(m+n)) = g((a+b)/(m+n))=1/(m+n)$.
Since $f(\theta)\ge g(\theta)$, 
we have $\theta \in [(a+b)/(m+n), b/n]$ and $g(\theta) \le 1/(m+n)$.
\end{proof}

The Lagrange number of an irrational number
$\theta$ is defined by
\[ 
L(\theta) = 
\sup
\left\{
L > 0 \mid q|q\theta-p| < \frac{1}{L} \mbox{ for infinitely many } \frac{p}{q}
\right\}.
\]
It is known that
$L(\theta) \ge \sqrt{5}$ 
for any $\theta \in \real \setminus \rat$,
see \citep{LeVeque1977}.

We say that $\theta\in\real$ is badly approximable 
if 
there exists $C>0$ such that
\[ 
q |q\theta - p| \ge C
\]
for all fractions $p/q \neq \theta$.
$\theta$ is badly approximable 
if and only if 
partial quotients of the continued fraction expansion are bounded, i.e., 
there exists some constant $M>0$ such that $a_j \le M$ for any $j\ge0$.
In particular, a quadratic irrational number is badly approximable.
Badly approximable numbers play an important role in spiral lattices \citep{Akiyama2020,Yamagishi2021,Tevet2025}.

\begin{lemma}
Suppose that $\theta$ is badly approximable,
so $a_{j} \le M$, $j\ge0$.
Then we have
\begin{equation}
\label{r1}
 \frac{1}{(M+2)q_j^2} \le \left| \theta - \frac{p_j}{q_j} \right|
 \le \frac{1}{q_j^2}, 
\end{equation}
\begin{equation}
\label{36}
\frac{1}{(M+2)^3 q_j^2} 
 \le \left| \theta - \frac{p_{j,k}}{q_{j,k}} \right|
 \le \frac{1}{q_j^2} .
\end{equation}
\begin{equation}
\label{37}
\frac{1}{(M+2)^2 q_j} \le |q_{j,k}\theta - p_{j,k}|
 \le \frac{1}{q_j},
\end{equation}
for $j>0$, $0 < k \le a_{j+1}$.
\end{lemma}

\begin{proof}
Equation (\ref{r1}) follows from Equation (\ref{35}).
For Equations (\ref{36}) and (\ref{37}),
\[ 
|q_{j,k} \theta - p_{j,k}| 
\le \left| q_{j,k} \left( \frac{p_j}{q_j} \right)-p_{j,k} \right| = \frac{1}{q_j},
\]
\[ 
\left| 
\theta - \frac{p_{j,k}}{q_{j,k}}
\right|
 = \frac{|q_{j,k}\theta - p_{j,k}|}{q_{j,k}} 
 \le 
 \frac{1}{q_{j,k}q_j} \le \frac{1}{q_j^2},
\]
\begin{align*}
 \left| \theta - \frac{p_{j,k}}{q_{j,k}} \right|
   & \ge \left| \theta - \frac{p_{j+1}}{q_{j+1}} \right|
 = \frac{1}{(\theta_{j+2}q_{j+1}+q_j)q_{j+1}}
\\
& \ge \frac{1}{((M+1)^2+1)(M+1)q_j^2}
 \ge \frac{1}{(M+2)^3q_j^2} ,
\\
|q_{j,k}\theta - p_{j,k}|
 &\ge |q_{j+1}\theta - p_{j+1}|
  = \frac{1}{(\theta_{j+2}q_{j+1}+q_j)}
\\
  & \ge \frac{1}{((M+1)^2+1)q_j}
  \ge \frac{1}{(M+2)^2q_j} .
\end{align*}
\end{proof}

\section{Local deformations of Voronoi cells}

In this paper, 
we consider spiral lattices in the complex plane $\cx$.
A complex number $z$ in $\cx$ is a number determined by a pair of two real numbers $x$ and $y$,
and $z$ is represented by $z = x + \rmi y \in \cx$, where the notation $\rmi$ is the imaginary unit defined by $\rmi^2 = -1$.
In particular, $z = x + \rmi y \in \cx$ can be identified with a point $(x,y)$ in the two-dimensional space $\real^2$.
Moreover, 
by using the polar coordinates for $(x,y) \in \real^2$,
$z = x + \rmi y \in \cx$ is represented as $z = r \exp(2\pi \rmi \theta) = r \cos(2\pi \theta) + \rmi r \sin(2\pi \theta)$.
$r = |z|$ is called the absolute value and $2\pi \theta = \arg(z)$ is the argument,
where the argument at $z=0$ is not defined.
Also, the principal argument $\Arg(z)$ satisfies $-\pi < \Arg(z) \leq \pi$.

\begin{figure}
\centering
\includegraphics[width=13cm]{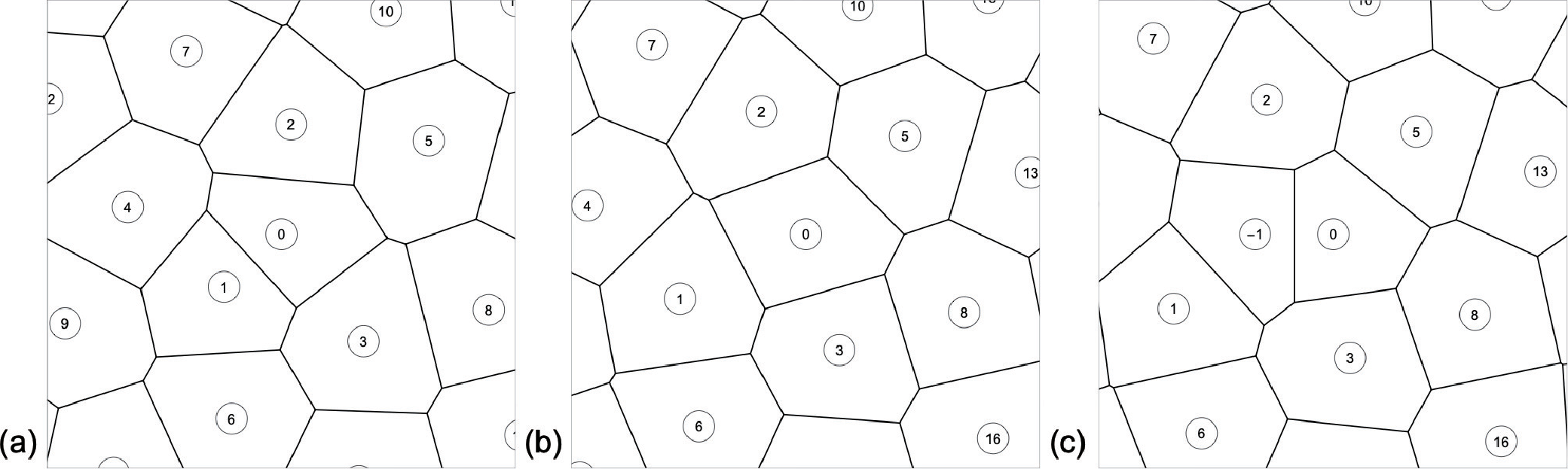}
\caption{
Local deformations of Voronoi cells around $z(\nu,0) \in S(\alpha, \theta, \nu)$ with $\alpha=1/2$ and $\theta = \tau$.
(a) $\nu = 0$. 
(b) $\nu = 1/2$.
(c) $\nu = 1$.
}
\label{Figure_1_2}
\end{figure}

To mathematically analyze the details of polygons in Voronoi tessellations of the parabolic spiral lattice $P(\theta)$, 
we consider the following general Archimedean spiral lattice $S$ with a continuous parameter $\nu \geq 0$ and a radial exponent $\alpha>0$.
\[ 
S = S(\alpha,\theta,\nu) = \set{z(\nu,k) \mid k\ge -\nu, \ k\in \zahl}
\]
with the divergence angle $\theta \in \real$, 
where the $k$-th element is defined by 
\[
z(\nu,k) = (\nu+k)^\alpha \exp(2\pi\rmi k\theta) 
= x(\nu,k) + \rmi y(\nu,k),
\]
\[ 
x(\nu,k) = (\nu+k)^\alpha \cos(2\pi k\theta), 
\]
\[
y(\nu,k) = (\nu+k)^\alpha \sin(2\pi k\theta).
\]
In the above spiral lattice $S$, 
the spiral lattice $S$ with $\alpha=1/2$ and $\nu = 0$ corresponds to the parabolic spiral lattice $P(\theta)$ defined by Equation (\ref{parabolic_spiral_lattice_P}). 
By introducing the continuous parameter $\nu$, 
we have 
\[ 
S(\alpha,\theta,\nu) = e^{2\pi\rmi\theta}S(\alpha,\theta,\nu+1).
\]
This implies that the local arrangement of $S(\alpha,\theta,k)$ around $z(k,0)$ is similar to the arrangement of $S(\alpha,\theta,0)$ around $z(0,k)$.
Therefore, we should consider local deformations of Voronoi cells around $z(\nu,0)$ by changing the parameter $\nu$, 
which are shown in Figure \ref{Figure_1_2}.

\section{Local parastichy fractions in the Voronoi tessellation}

In this section,
we define the (local) parastichy fraction pairs in general Archimedean spiral lattices $S = S(\alpha,\theta,\nu)$
by using the Voronoi tessellation \citep{Aurenhammer1991} and the Delaunay triangulation \citep{Cheng2012}, 
and we show that a parastichy fraction pair is a Farey pair. 

\subsection{Voronoi tessellation and Delaunay triangulation}
The Voronoi region of a site $z(\nu,k) \in S$ consists of all points closer to $z(\nu,k)$ than to any other site, 
and it is mathematically defined as follows.
\[
T(z(\nu,k)) = 
\{
w \in \cx \mid |w-z(\nu,k)| \le |w-z(\nu,j)| 
\ \mbox{for all} \ 
z(\nu,j) \in S
\}.
\]

A line segment $[z(\nu,j), z(\nu,k)]$ is called a (strong) Delaunay edge 
if there exists a disk $D$ such that $D^\circ \cap S=\emptyset$ and $\partial D \cap S = \set{z(\nu,j),z(\nu,k)}$ hold, 
where the notations $D^\circ$ and $\partial D$ indicate the interior and the boundary of a disk $D$, respectively.
It is also called a weak Delaunay edge 
if there exists a disk $D$ such that $D^\circ \cap S=\emptyset$ and $z(\nu,j), z(\nu,k) \in \partial D$ hold.
A convex polygon with the sites $z(\nu,{j_1}), \cdots, z(\nu,{j_\ell})$
is called a (strongly) Delaunay polygon 
if there exists a disk $D$ such that $D^\circ \cap S=\emptyset$ and $\partial D \cap S = \set{z(\nu,{j_1}),\cdots, z(\nu,{j_\ell})}$ hold.
In particular, a Delaunay polygon with four sites is called a Delaunay quadrilateral.

Two (strongly) Delaunay edges do not intersect
(That is, they have a common point only at their endpoint), and 
two (strongly) Delaunay polygons have a common point only on their boundary.
The Delaunay triangulation of $S$
is defined as a graph $\DT(\alpha,\nu,\theta) = (V_\DT, E_\DT)$ which consists of 
the vertex set $V_\DT = S$ and the set $E_\DT$ of (strongly) Delaunay edges.

Two Voronoi regions have a common point
$T(z(\nu,j)) \cap T(z(\nu,k)) \neq \emptyset$
if and only if the line segment
$[z(\nu,j), z(\nu,k)]$ is weakly Delaunay.
Two Voronoi regions have more than a common point
$\# (T(z(\nu,j)) \cap T(\nu,k)) \ge 2$ 
if and only if 
$[z(\nu,j),z(\nu,k)]$ is (strongly) Delaunay.

\subsection{Parastichy fraction pair}
We define a parastichy fraction pair of a single site $z(\nu,k)$ in the Voronoi tessellation of the spiral lattice $S$ as follows.
A pair of fractions $a/m < b/n$ is called a
parastichy fraction pair of $z(\nu,k)$ if
\begin{equation}
\label{33}
-\frac{1}{2} < n\theta - b \le 0 \le m\theta - a < \frac{1}{2}
\end{equation}
holds, 
and two line segments $[z(\nu,k),z(\nu,k+m)]$ and $[z(\nu,k),z(\nu,k+n)]$ are the edges of the same Delaunay polygon. 

Let $\nu\ge0$, and consider a mapping
\[ 
\varphi_\nu(r,\theta) = (\nu+r)^\alpha \exp(2\pi\rmi \theta)
\]
for all $r>-\nu$ and $-1/2 < \theta < 1/2$.
We say that a domain $D$ is convex in 
polar coordinates if
$\varphi_\nu^{-1}(D) \subset \cx$ is convex.

\begin{lemma}
\label{31_1}
Suppose that $a/m < b/n$ is a parastichy fraction pair of $z(\nu,0)$ in $S = S(\alpha,\theta,\nu)$,
and that the circumdisk $D$ of 
$\triangle(z(\nu,m), z(\nu,0), z(\nu,n))$ is convex in polar coordinates.  
Then $mb-na=1$.
\end{lemma}

\begin{proof}
Suppose that $mb-na>1$.
By Pick's theorem,
there exist $s,t\ge0$ such that $s+t\le1$ and
$(k,c):=s(m,a)+t(n,b) \in \zahl^2\setminus\set{(0,0),(m,a),(n,b)}$.
Since $z(\nu,0) = \varphi_\nu(0,0)$,
$z(\nu,m) = \varphi_\nu(m,m\theta-a)$,
$z(\nu,n) = \varphi_\nu(n,n\theta-b)$ and
$D$ is convex in polar coordinates, we have
$(k,c) \in \varphi_\nu^{-1}(D)^\circ$, 
so 
$z(\nu,k) \in D^\circ$.
This implies that
$\triangle(z(\nu,0), z(\nu,m), z(\nu,n))$ is not
weakly Delaunay, so $a/m,b/n$ is not a parastichy fraction pair.
\end{proof}

\begin{lemma}
\label{30}
Suppose that 
$a/m < b/n$ is a parastichy fraction pair of $z(\nu,0)$ 
and that the circumdisk $D$ of 
$\triangle(z(\nu,m), z(\nu,0), z(\nu,n))$
is convex in polar coordinates.
Then the Delaunay polygon $K$ 
having the edges $[z(\nu,0), z(\nu,m)]$ and $[z(\nu,0), z(\nu,n)]$
is either the triangle $\triangle(z(\nu,0), z(\nu,m), z(\nu,n))$
or the quadrilateral $\square(z(\nu,0), z(\nu,m), z(\nu,m+n), z(\nu,n))$.
\end{lemma}

\begin{proof}
Suppose that $z(\nu,k) \in \partial D$, 
and $z(\nu,k)$ is 
contained in the angular region
$\set{(1-s-t) z(\nu,0) + s z(\nu,m) + t z(\nu,n) 
\mid  s,t >0}$.
Then we can see that
\[ (k,k\theta- \floorceil{k\theta})
 = k_1 (m,m\theta- a) + k_2 (n,n\theta- b)
\]
for some $k_1, k_2 \in \zahl_{>0}$.

The convex set $\varphi_\nu^{-1}(D)$ contains
 $(m, m \theta - a)= \varphi_\nu^{-1}(z(\nu,m))$,
$(n,n\theta-b) = \varphi_\nu^{-1}(z(\nu,n))$,
and $(k,k\theta-c) = \varphi_\nu^{-1}(z(\nu,k))$.
If $k_1 >1$ or $k_2>1$,
we have $(m+n,(m+n)\theta-(a+b)) \in (\varphi^{-1}(D))^\circ$,
contradicting $K$ is a Delaunay polygon.
So we obtain $k_1 = k_2 = 1$ and $z(\nu,k) = z(\nu,m+n)$.
\end{proof}

If $K = \square(z(\nu,0),z(\nu,m),z(\nu,m+n),z(\nu,n))$ 
is a Delaunay polygon and its circumdisk
is convex in polar coordinates,
there exists a small $\varepsilon>0$
such that $z(\nu-\varepsilon,0)$ has a parastichy fraction pair $a/m, b/n$,
and $z(\nu+\varepsilon,0)$ has a parastichy fraction pair $a/m,(a+b)/(m+n)$ 
or $b/n, (a+b)/(m+n)$.
We say that $S$ has a regular parastichy transition
at $z(\nu,0)$.

\begin{proposition}
\label{31}
Suppose that $\alpha\ge1$, or $1/2 \le \alpha$, $0<\theta<1$ and 
\begin{equation}
\label{29}
\nu \ge \nu_0 := \max
\left\{
\frac{1}{\theta}, \frac{1}{1-\theta}, \frac{1}{|1-2\theta|}, \frac{1}{|1-3\theta|}, \frac{1}{|2-3\theta|}
\right\}.
\end{equation}
Let $a/m,b/n$ be a parastichy fraction pair at $z(\nu,0)$,
and $K$ is a Delaunay polygon having the edges
$[z(\nu,0),z(\nu,m)]$ and $[z(\nu,0),z(\nu,n)]$.
Then, the circumdisk of $K$ is convex in polar coordinates, 
i.e., an interval $[a/m,b/n]$ is a Farey interval containing $\theta$.
\end{proposition}

The proof of Proposition~\ref{31} is given in Appendix~\ref{app:prop5}.

\section{Richards formula}

In this section,
we provide a rigorous proof for the Richards formula 
approximating $\nu$ when the quadrilateral $\square(z(\nu,0),z(\nu,m),z(\nu,m+n),z(\nu,n))$
forms a Delaunay polygon in $S=S(\alpha,\theta,\nu)$.
The original version \citep{Richards1951} was provided for logarithmic spiral lattices.

Assume that $\theta$ is badly approximable, so $a_j \le M$.
Let
$m=q_j$, 
$a=p_j = \floorceil{m\theta}$, 
$n=q_{j,\ell}$,
$b=p_{j,\ell} = \floorceil{n\theta}$, 
$0 < \ell \le a_{j+1}$.
Let
\[
  R = R(m,n) = \frac{\alpha}{2\pi} 
  \sqrt{\frac{-mn}
   {(m\theta-\floorceil{m\theta})(n\theta-\floorceil{n\theta})}}.
\]

In general, the four points $z_j = x_j + \rmi y_j$, $j=1,2,3,4$ lie on a same circle
if and only if $\incircle(z_1,z_2,z_3,z_4)=0$, where
\[
\incircle(z_1,z_2,z_3,z_4) 
= \det \begin{pmatrix}
x_1^2 + y_1^2 & x_1 & y_1 & 1 \\
x_2^2 + y_2^2 & x_2 & y_2 & 1 \\
x_3^2 + y_3^2 & x_3 & y_3 & 1 \\
x_4^2 + y_4^2 & x_4 & y_4 & 1 
\end{pmatrix}.
\]
The point $z_4$ lies inside the circumcircle of $\triangle(z_1,z_2,z_3)$ 
if and only if
\[
 \incircle(z_1,z_2,z_3,z_4)
  \det\begin{pmatrix}
x_1 & y_1 & 1 \\
x_2 & y_2 & 1 \\
x_3 & y_3 & 1
 \end{pmatrix}
 >0.
\]

We prepare some estimates using the Taylor expansion.
\begin{lemma}
Suppose that $\alpha>0$, $0 < x \le \min\set{1,1/
{(2\alpha)}}$.  Then
\begin{enumerate}
\item[(i)] $(1+x)^\alpha \le 1 + 2\alpha x \le 2$, and 
\item[(ii)] $|(1+x)^\alpha - 1 - \alpha x| \le \alpha |\alpha-1| x^2$.
\end{enumerate}
\end{lemma}
\begin{proof}
(i).  By the Taylor theorem, there exists $0 < c < x$ such that
$(1+x)^\alpha = 1 + \alpha (1+c)^{\alpha-1} x$.
If $0 < \alpha \le 1$, then $(1+c)^{\alpha-1}\le1$, so 
$(1+x)^\alpha = 1 + \alpha (1+c)^{\alpha-1} x \le 1 + \alpha x$.

If $\alpha \ge 1$ and $0 < x \le 1/
{(2\alpha)}$, let
$f(x) = (1+x)^\alpha - 1 - 2\alpha x$.
Then $f(0)=0$ and
$f'(x) = \alpha((1+x)^{\alpha-1}-2)
 \le \alpha((1+1/2\alpha)^{\alpha-1}-2)
  \le \alpha(\sqrt{e}-2) < 0$.
Therefore, we have $f(x)\le0$ for $0 \le x \le 1/
{(2\alpha)}$.

\noindent
(ii). By the Taylor theorem again, there exists $0 < c < x$ such that 
\[ (1+x)^\alpha = 1 + \alpha x + \frac{\alpha(\alpha-1)}{2}(1+c)^{\alpha-2} x^2.
\]
If $0 < \alpha \le 2$, then $(1+c)^{\alpha-2}\le1$ and
$| (1+x)^\alpha - 1 - \alpha x| \le {\alpha|\alpha-1|}x^2/2$.
If $\alpha>2$ and $0 < x < 1/
{(2\alpha)}$, then 
$(1+c)^{\alpha-2} \le (1+1/2\alpha)^{\alpha-2} < \sqrt{e} < 2$ and
$(1+x)^\alpha - 1 - \alpha x \le \alpha(\alpha-1) x^2$.
\end{proof}

Let
\begin{align*}
\hatz(\nu,k) &= \hatx(\nu,k) + \rmi \haty(\nu,k), \\
\hatx(\nu,k) &= \nu^\alpha + \alpha k \nu^{\alpha-1}, \\
\haty(\nu,k) &= 2\pi \nu^\alpha (k\theta- \floorceil{k\theta}),
\end{align*}
for $k=m,n,m+n,0$.
By $mb-na=\pm1$, we have
\begin{align*}
 & |\incircle(\hatz(\nu,m), \hatz(\nu,n), \hatz(\nu,m+n),
 \hatz(\nu,0)) |
 \\
 &= 4\pi \alpha \nu^{4\alpha-3}
  | \alpha^2 mn+4\pi^2\nu^2
   (m\theta-\floorceil{m\theta})(n\theta-\floorceil{n\theta})|
 \\
 &= 4\pi\alpha^3 m n \nu^{4\alpha-3} |\nu^2 - R^2| /R^2.
\end{align*}
By $m \le n \le (M+1)m$, we have
\[ \frac{1}{(M+2)^4 m^4}
 \le \left| (\theta-\frac{a}{m})(\theta-\frac{b}{n}) \right|
 \le \frac{1}{m^4}
\]
and
\[ \frac{\alpha}{2\pi}m^2 \le {R} \le \frac{\alpha (M+2)^2}{2\pi}m^2.
\]

Assume that $\nu \in [\nu_\low, \nu_\high]$,
where
\begin{equation*}
 \ \nu_\low = C_\low m^2,
 \ C_\low = {\alpha}/{
 {(4\pi)}},
 \ \nu_\high = C_\high m^2,
 \ C_\high = {3\alpha(M+2)^2}/{
 {(4\pi)}},
\end{equation*} 
and
\begin{equation*}
 m \ge m_\low := 4\pi (M+2) \max\set{2,1/\alpha}.
\end{equation*}
Then
\[ (m+n)/\nu \le \min\set{1,1/
{(2\alpha)}}.
\]

\begin{lemma}
If $m\ge m_\low$ and $\nu \ge \nu_\low$, then
\begin{enumerate}
\item[(i)]
$|\haty(\nu,k)|
\le 2\pi \nu^\alpha /m$,
\item[(ii)]
$|y(\nu,k)|
 \le 4\pi\nu^\alpha/m$,
\item[(iii)]
$|\hatx(\nu,k) - \hatx(\nu,0)|
\le 4\pi(M+2)\nu^\alpha/m$,
\item[(iv)]
$|x(\nu,k) - x(\nu,0)|
 \le 8\pi (M+2) \nu^\alpha / m$,
\item[(v)]
$|y(\nu,k) - \haty(\nu,k)|
\le 4\pi^2 (4M+9) \nu^\alpha  / m^2$, and
\item[(vi)]
$|x(\nu,k) - \hatx(\nu,k)|
\le C_1 \nu^\alpha / m^2$.
\end{enumerate}
for $k=m,n,m+n$, $C_1 = 4\pi^2 (1 + 4|\alpha-1|(M+2)^2/\alpha)$.
\end{lemma}
\begin{proof}
(i).
$|n\theta-b| \le |n(a/m)-b| = 1/m$,
$|m\theta-a| \le |m (b/n) - a| = 1/n \le 1/m$
and similarly, $|(m+n)\theta-(a+b)| \le 1/m$. 
So
\[
 |\haty(\nu,k)|
 = 2\pi \nu^\alpha |k\theta- \floorceil{k\theta}| 
 \le 2\pi \nu^\alpha /m
\]
for $k=m,n,m+n$.

\noindent (ii). 
$(\nu+k)^\alpha = \nu^\alpha (1+k/\nu)^\alpha \le 2\nu^\alpha$,
$|\sin2\pi k\theta| \le 
2\pi |k\theta - \floorceil{k\theta}| \le 2\pi/m$,
so
\[ |y(\nu,k)|
 = (\nu+k)^\alpha |\sin2\pi k\theta| \le 4\pi\nu^\alpha/m
\]
for $k=m,n,m+n$.

\noindent
(iii).
$\alpha/\nu \le 4\pi/m^2$, $k \le (M+2)m$,
so
\[
\hatx(\nu,k) - \hatx(\nu,0)
 = \alpha k \nu^{\alpha-1} \le 4\pi(M+2)\nu^\alpha/m.
\]

\noindent
(iv).
\begin{align*}
 x(\nu,k) - x(\nu,0)
 &=  (\nu+k)^\alpha \cos2\pi k\theta - \nu^\alpha
 \le \nu^\alpha((1+k/\nu)^\alpha - 1)
\\
& \le 2\alpha k \nu^{\alpha-1}
 \le 8\pi(M+2)\nu^\alpha/m .
\end{align*}

\noindent(v).
\[ |\sin2\pi k\theta - 2\pi(k\theta-\floorceil{k\theta}) |
 \le (2\pi(k\theta-\floorceil{k\theta}))^3/6
 \le 4\pi^3/3m^3 \le 4\pi^2/m^2,
\]
so
\begin{align*}
 |y(\nu,k) - \haty(\nu,k)|
  & = |(\nu+k)^\alpha\sin2\pi k\theta 
 - 2\pi\nu^\alpha(k\theta - \floorceil{k\theta})|
 \\
  &\le \nu^\alpha((1+k/\nu)^\alpha-1) |\sin2\pi k\theta| 
 + \nu^\alpha |\sin2\pi k\theta - 2\pi(k\theta - \floorceil{k\theta})|
\\ &\le \frac{8\pi(M+2)}{m} \frac{2\pi}{m}\nu^\alpha
 + \frac{4\pi^2}{m^2}\nu^\alpha
 = \frac{4\pi^2(4M+9)}{m^2}\nu^\alpha.
\end{align*}

\noindent(vi).
\begin{align*}
 |x(\nu,k) - \hatx(\nu,k)|
 &= |(\nu+k)^\alpha \cos2\pi k\theta 
  - \nu^\alpha - \alpha k \nu^{\alpha-1}|
  \\
 &\le (\nu+k)^\alpha |\cos2\pi k\theta - 1|
  + \nu^\alpha ((1+k/\nu)^\alpha - 1 - \alpha k/\nu)  
\\
 & \le 2\nu^\alpha \frac{2\pi^2}{m^2} + \nu^\alpha \alpha |\alpha-1| \frac{(M+2)^2m^2}{\nu^2}
\\
& \le 4\pi^2 
\left( 1 + \frac{4|\alpha-1|}{\alpha} (M+2)^2 \right)
 \frac{\nu^\alpha}{m^2}.
\end{align*}
\end{proof}

For readability, we denote by
\begin{align}
\label{39}
&\incircle(z(\nu;m,n,m+n,0)) \nonumber \\ 
&= \incircle(z(\nu,m),z(\nu,n),z(\nu,m+n),z(\nu,0)).
\end{align}

\begin{lemma}
\label{32}
Assume that $\theta$ is badly approximable, so $a_j \le M$.
If $m \ge m_\low$ and $\nu_\low \le \nu \le \nu_\high$,
there exist $C=C_\perturb>0$ depending only on
$\alpha, M$ such that
\begin{align*}
&|\incircle(z(\nu;m,n,m+n,0))
 - \incircle(\hatz(\nu;m,n,m+n,0))|
 \le C_\perturb \nu^{4\alpha} / m^{5}.
\end{align*} 
\end{lemma}
\begin{proof}
Denote $z_k=z(\nu,k)$, $\hatz_k = \hatz(\nu,k)$, $k=m,n,m+n,0$.
Denote
any positive constant that depends only on $M$ and $\alpha$ by $C>0$.
We have
\begin{align*}
 ||z_k-z_0|^2 - |\hatz_k - \hatz_0|^2|
 & = |(x_k-\hatx_k) (x_k+\hatx_k-2x_0)|
  + |(y_k - \haty_k)(y_k + \haty_k)|
  \\
  & \le
   (C\nu^\alpha/m^{2})(C\nu^\alpha/m)
   + (C\nu^\alpha/m^{2})(C\nu^\alpha/m)
 \\
 &  = C \nu^{2\alpha}/m^3,
\end{align*}
\[ |\hatz_k - \hatz_0|^2
 = (\hatx_k - \hatx_0)^2 + \haty_k^2
 \le C \nu^{2\alpha}/m^2
\]
for $k=m,n,m+n$, and
\begin{align*}
& |\incircle(z_m,z_n,z_{m+n},z_0)
  - \incircle(\hatz_m,\hatz_n, \hatz_{m+n}, \hatz_0)|
\\
& = |\incircle(z_m-z_0, z_n-z_0, z_{m+n}-z_0, 0) 
 - \incircle(\hatz_m - \hatz_0, \hatz_n - \hatz_0,
   \hatz_{m+n} - \hatz_0, 0)|
\\
& \le 6 \max||z_k-z_0|^2-|\hatz_k-\hatz_0|^2|
  \max|x_k-x_0| \max|y_k|
\\
& \quad 
+ 6 \max|\hatz_k-\hatz_0|^2 \max|x_k-\hatx_k| \max|y_k|
\\
&\quad
+ 6 \max|\hatz_k-\hatz_0|^2 \max|\hatx_k-\hatx_0|
  \max|y_k-\haty_k|
\\
& \le C(\nu^{2\alpha}/m^{3})(\nu^\alpha/m) (\nu^\alpha/m)
+ C(\nu^{2\alpha}/m^{2})(\nu^\alpha/m^2) (\nu^\alpha/m)
+ C(\nu^{2\alpha}/m^{2})(\nu^\alpha/m) (\nu^\alpha/m^2)
\\
&= C_\perturb\nu^{4\alpha}/m^5 ,
\end{align*}
where $\max$ is the maximum value when $k=m,n,m+n$.
\end{proof}

\begin{lemma}
Suppose that
$m \ge m_\existence := C_\perturb C_\high^3 / 
{(2\pi\alpha^3)}$.
There exists
$\nu_\sol \in [\nu_\low, \nu_\high]$ such that
\begin{equation}
\label{38}
\incircle(z(\nu_\sol;m,n,m+n,0))=0.
\end{equation}
\end{lemma}
\begin{proof}
For $\nu= \nu_\low$, we have $\nu_\low \le R/2$ and
\begin{align*}
& \incircle(\hatz(\nu_\low;m,n,m+n,0)) 
\\
&\le 4\pi\alpha^3 mn(\nu_\low)^{4\alpha-3} ((1/2)^2-1)
 \le -3 \pi \alpha^3 mn(\nu_\low)^{4\alpha-3}
   < 0,
\end{align*}
so
\begin{align*}
&\incircle(z(\nu_\low;m,n,m+n,0)) 
\\
& \le \incircle(\hatz(\nu_\low;m,n,m+n,0))
  + C_\perturb \nu_\low^{4\alpha}/m^5
\\
&\le - \frac{\nu_\low^{4\alpha}}{m^4}
 (\frac{3\pi\alpha^3}{C_\high^3} - \frac{C_\perturb}{m})
 \le - \frac{\nu_\low^{4\alpha}}{m^4} \frac{\pi\alpha^3}{C_\high^3}
 <0.
\end{align*}
For $\nu= \nu_\high$, we have $\nu_\high\ge3R/2$ and
\[ 
 \incircle(\hatz(\nu_\high;m,n,m+n,0))
 \ge 4\pi\alpha^3 mn (\nu_\high)^{4\alpha-3} ((3/2)^2-1)
  >0,
\]
so
\begin{align*}
 \incircle(z(\nu_\high;m,n,m+n,0)) 
&\ge \incircle(\hatz(\nu_\high;m,n,m+n,0)) 
   - C_\perturb \nu_\high^{4\alpha}/m^5
\\
&\ge \frac{\nu_\low^{4\alpha}}{m^4}
 (\frac{5\pi\alpha^3}{C_\high^3} - \frac{C_\perturb}{m})
 \ge \frac{\nu_\low^{4\alpha}}{m^4} \frac{3\pi\alpha^3}{C_\high^3}
 >0.
\end{align*}
By the Intermediate Value Theorem, there exists a zero
$\nu_\sol$ between $\nu_\low$ and $\nu_\high$.
\end{proof}

\begin{lemma}
The solution $\nu = \nu_\sol$ of the equation
Equation (\ref{38}) is unique.
\end{lemma}

\begin{proof}
Equation (\ref{39}) is written as
\[ 
\incircle(z(\nu;m,n,m+n,0))
 = A_{m,n} B_{m,n} \sin2\pi m\theta 
  -  A_{n,m} B_{n,m} \sin 2\pi n \theta , 
\]
where
\begin{align*}
A_{m,n} 
&:= (\nu+m+n)^\alpha(\nu+m)^\alpha - \nu^\alpha(\nu+n)^\alpha
 \\
B_{m,n} &:= (\nu+m)^\alpha(\nu+n)^\alpha + \nu^\alpha(\nu+m+n)^\alpha
\\
& \quad - ((\nu+m+n)^\alpha(\nu+n)^\alpha + \nu^\alpha(\nu+m)^\alpha)
 \cos2\pi n\theta . 
\end{align*}
We have
\begin{align*}
 & \frac{A_{n,m}^2}{\alpha n}
 \frac{\partial}{\partial \nu} (\frac{B_{m,n}}{A_{n,m}})
 \\
 &= (\nu+m+n)^{\alpha-1}(\nu+m)^{\alpha-1}
 (\nu^{2\alpha}+(\nu+n)^{2\alpha} - 2 \nu^\alpha(\nu+n)^\alpha \cos2\pi n\theta) \\
  & + \nu^{\alpha-1} (\nu+n)^{\alpha-1}
  ((\nu+m+n)^{2\alpha}+(\nu+m)^{2\alpha} 
    - 2 (\nu+m+n)^\alpha (\nu+m)^\alpha \cos2\pi n\theta) 
    \\
    &> 0,
\end{align*}
and similarly $\partial(B_{n,m}/A_{m,n})/\partial \nu>0$.
 Assuming 
$\sin2\pi m\theta > 0 > \sin 2\pi n\theta$, we have
$(\partial/\partial \nu)(\incircle(z(\nu;m,n,m+n,0))/A_{m,n}A_{n,m}) >0$.
The case
$\sin 2\pi m\theta < 0 < \sin 2\pi n\theta$ can be shown in a similar way.
\end{proof}

\begin{theorem}[Richards formula]
Assume that $\theta$ is badly approximable, 
$a_j \le M$ for all $a_j$.
Let $m = q_j$, $n = q_{j,\ell}$, $0 < \ell \le a_{j+1}$.
Suppose that $m \ge m_\existence$.
Denote
the solution of Equation (\ref{38})
 by $\nu = \nu_\sol = \nu_\gb(m,n)$.
Then we have
\[ \frac{|\nu_\sol - R|}{R} \le \frac{C}{m}
\]
where $C = C_\perturb(C_\high)^3/4\pi\alpha^3$.
That is,
\begin{equation}
\label{34}
 \nu_\sol = \nu_\gb(m,n)
= 
\frac{\alpha}{2\pi} 
  \sqrt{\frac{-mn}
  {(m\theta-\floorceil{m\theta})(n\theta-\floorceil{n\theta})}}
  \left( 1 + O\left(\frac{1}{m} \right) \right).
\end{equation}
\end{theorem}
\begin{proof}
If $\incircle(z(\nu_\sol;m,n,m+n,0))=0$,
Lemma~\ref{32} implies that
\[ |\incircle(\hatz(\nu_\sol;m,n,m+n,0))|
 \le C_\perturb(\nu_\sol)^{4\alpha}/m^5.
\]
We have $(\nu+R)/R\ge1$ for $\nu>0$, so
\begin{align*}
 \frac{|\nu_\sol - R|}{R}
  &\le  \frac{|(\nu_\sol)^2-R^2|}{R^2} 
  = \frac{|\incircle(\hatz(\nu_\sol;m,n,m+n,0))|}
       {4\pi\alpha^3 mn (\nu_\sol)^{4\alpha-3}}
 \\
 &\le \frac{C_\perturb(\nu_\sol)^{4\alpha}/m^5}
      {4\pi\alpha^3 mn(\nu_\sol)^{4\alpha-3}}
 \le \frac{C_\perturb (C_\high)^3}{4\pi\alpha^3 m} .
\end{align*}
\end{proof}

\section{Grain boundary in the Delaunay triangulation}

In this section, 
we define the Voronoi grain boundary of the Voronoi tessellation of the spiral lattice $S(\alpha, \theta, \nu)$,
as a subgraph of the Delaunay triangulation.
First, we define the set of local parastichy numbers as follows.
\[ 
\parastichy(z(\nu,k)) = \set{ \ell - k \mid [z(\nu,k),z(\nu,\ell)] \mbox{ is a Delaunay edge}}.
\]
We say that $z(\nu,k)$ is a grain site with the parastichy triple $m,n,m+n$ if
\[ 
\parastichy(z(\nu,k)) = \set{\pm m, \pm n, \pm(m+n)}.
\] 

Let $[a/{m}, b/{n}]$ be a Farey interval containing the divergence angle ${\theta}$.
Here, we assume that $m>n$ for simplicity, 
and we suppose that $\nu_\gb({m-n,n}) + m < \nu_\gb({m,n})$, 
and that 
$\nu_\gb({m,n}) + m+n < \nu_\gb({m,m+n})$
if $\theta \in (a/m,(a+b)/(m+n))$,
or $\nu_\gb({m,n}) + m+n < \nu_\gb({n,m+n})$ 
if $\theta \in ((a+b)/(m+n),b/n)$.
Note that the open interval $(a,b)$ can denote $\set{x \mid a > x > b}$ if $a>b$.
Then we have
\[ 
\parastichy(z(0,k)) = \set{\pm m, \pm n, \pm (m-n), m+n},
\deg(z(0,k)) = 7
\] 
if $0 < k - \nu_\gb({m,n}) <  n$,
\[ 
\parastichy(z(0,k)) = \set{\pm m, \pm n, n-m, m+n},
\deg(z(0,k)) = 6
\]
if $n \le k - \nu_\gb({m,n}) < m$,
\[ 
\parastichy(z(0,k)) = \set{\pm m, \pm n, m+n},
\deg(z(0,k)) = 5
\]
if $m \le k - \nu_\gb({m,n}) \le m+n$, 
and
\[
\parastichy(z(0,k)) = \set{\pm m, \pm n, \pm(m+n)},
\deg(z(0,k)) = 6
\]
if $m +n <k - \nu_\gb({m,n}) < \nu''- \nu_\gb({m,n})$,
where $\nu'' = \nu_\gb({m+n, m})$ or $\nu'' = \nu_\gb({m+n,n})$.
Therefore, we define the grain boundary graph $\GB(\theta,m,n)$ as
the subgraph of $\DT(\alpha,\theta,0)$ with the vertex set
\[ 
V_\DT({\GB}(\theta,m,n)) = \set{z(0,k) \mid 0 < k - \nu_\gb({m,n}) \le m+n}
\]
and the edge set
\begin{align*}
E_\DT({\GB}(\theta,m,n)) = 
&\set{ [z(0,k), z(0,k+m)]
\mid 0 < k - \nu_\gb({m,n}) \le n } \\
&\cup
\set{ [z(0,k), z(0,k-n)] 
\mid  n < k - \nu_\gb({m,n}) \le m + n}.
\end{align*}
The graph $\GB(\theta,m,n)$ is a cycle graph.
In Figure \ref{Figure_1},
each Voronoi grain boundary shown by blue Voronoi cells indicates
$\GB(\tau,q_{i+1},q_i)$ with $q_i=13,21,34$, and $55$, respectively.

\section{Shape limit of the Delaunay quadrilaterals}
\label{6}

\citet{Rothen1989I} showed the shape invariance of Voronoi cells for the linear lattice, under compression. 
\citet{Yamagishi2015} and \citet{Uezono2023} extended this result to the logarithmic spiral lattice,
and \citet{Yamagishi2018} extended it to the Archimedean spiral lattice with the radial exponent $\alpha=1$. 
In this section, we further extend it to general Archimedean spiral lattices, including parabolic spiral lattices.

Let $a/m, b/n$ be a parastichy fraction pair of $z(\nu,0)$.
The ratio
\[
A(a/m, b/n) = 
\frac{z(\nu,m) - z(\nu,0)}{z(\nu,n) - z(\nu,0)}
\] 
is called the shape parameter of  
$\square(z(\nu,0), z(\nu,n), z(\nu,m+n), z(\nu,m))$.  
Let $\Omega(\theta)$ be the limit set of $\set{A(a/m,b/n)}$,
where $(a/m, b/n)$ is an open interval on the Farey intervals containing $\theta$.

If the divergence angle $\theta$ is a quadratic irrational number, 
it has a periodic continued fraction expansion 
$${\theta}= [a_0;a_1,\dots,a_{j_0},\overline{b_1,\cdots,b_d}]$$
We may assume that $j_0, d$ are even ($j_0$ can be replaced by $j_0 + 1$, and $d$ by $2d$).
The quadratic irrational 
$$\omega_s = [\overline{b_s, \dots, b_d, b_1, \dots, b_{s-1}}]$$
with a purely periodic continued fraction,
$1\le s \le d$,
has a conjugate 
$$\omega'_s = - [\overline{b_{s-1}, \dots, b_1, b_d, \dots, b_{s}}]^{-1}$$
for the polynomial $h_s(X) = (X - \omega_s)(X - \omega'_s) \in \Q[X]$.

\begin{theorem}
\label{thm_6_1}
Suppose that ${\theta}$ is badly approximable.
Then, $\Omega(\theta)$ is a bounded subset of $\rmi\real$.
If $\theta$ is a quadratic irrational, then
\begin{equation}
\Omega(\theta)
= \set{ \imaginary \sqrt{-h_{s}(k)^{(-1)^s}} \mid
 1 \le s \le d,  0 \le k \le b_{s}},
\end{equation}
and it is a finite set.
\end{theorem}

\begin{proof}
By Equation (\ref{34}), 
we have
\begin{align*}
\frac{z(\nu,m) - z(\nu,0)}{z(\nu,n) - z(\nu,0)}
&= \frac{\alpha m/\nu + 2\pi\rmi(m\theta - a) + O(m^{-2})}
 {\alpha n/\nu + 2\pi\rmi(n\theta - b) + O(m^{-2})}
 \\
&= \frac{\alpha m/\nu + 2\pi\rmi(m\theta - a)}
 {\alpha n/\nu + 2\pi\rmi(n\theta - b)} (1 + O(1/m))
 \\
&= \rmi \sqrt{\frac{m(m\theta - a)}{n(b - n\theta)}}
(1 + O(1/m)).
\end{align*}

If $a/m= p_{i,k}/q_{i,k}$, $b/n=p_i/q_i$ for $i$ odd and $0 \le k \le a_{i+1}$,
then
\[
\frac{m(m\theta - a)}{n(b - n\theta)}
= \frac{q_{i,k}}{q_i}(\theta_{i+1}-k)
= [k;a_i,\dots,a_1] [a_{i+1}-k; a_{i+2}, \dots]
\]
If $a/m = p_i/q_i$, $b/n = p_{i,k}/q_{i,k}$ for $i$ even
and $0 \le k \le a_{i+1}$,
then
\[
\frac{m(m\theta - a)}{n(b - n\theta)}
= \frac{q_i}{q_{i,k}(\theta_{i+1}-k)}
= [k;a_i,\dots,a_i]^{-1} 
[a_{i+1} - k;a_{i+2},\dots]^{-1} .
\]
Therefore, the limit set $\Omega(\theta)$ is bounded if $\theta$ is badly approximable.
If $\theta$ is a quadratic irrational, 
$\Omega(\theta)$ is a finite set consisting of
\begin{align*}
&\rmi ([k; \overline{b_{s}, \dots, b_1, b_d, \dots, b_{s+1}} ] 
 \cdot [ b_{s+1} - k; \overline{b_{s+2},  \dots, b_d, b_1, \dots, b_{s+1}} ])^{1/2} \\
& = \rmi \sqrt{(k - \omega'_{s+1} ) ( -k + \omega_{s+1})} \\
&= \rmi \sqrt{- h_{s+1}(k)}
\end{align*}
for $s$ odd and $0 \le k \le b_{s+1}$,
and $\rmi / \sqrt{-h_{s+1}(k)}$ for $s$ even and $0 \le k \le b_{s+1}$.
This completes the proof.
\end{proof}

\begin{corollary}
If the continued fraction expansion of ${\theta}$ has 
partial quotients
$a_j = 1$ for $j$ large, 
then $\Omega(\theta) = \set{\imaginary}$.
\end{corollary}

\begin{proof}
The golden section $\tau = (1+\sqrt{5})/2 = [1; \overline{1}]$ is a
root of $h(x) = x^2 -x -1$, and we have $-h(1) = 1$.
\end{proof}

\section{Nearest neighbor parastichy number and best approximation}

The nearest neighbor graph is essentially 
{an alternative}
to disk packing. 
\citet{Yamagishi2017} showed that 
the disk packing on the logarithmic spiral lattice
\citep{vanIterson1907,Rothen1989II} can be
regarded as a nearest neighbor graph with respect to the triangular ratio metric \citep{Barrlund1999}.
{For the parabolic spiral lattice, 
we consider the nearest neighbor graph
instead of the disk packing.}

A site $z(\nu,k+\beta)$ is called a nearest neighbor of $z(\nu,k)$
if $\beta\neq0$ and 
\[ |z(\nu,k+\beta)-z(\nu,k)| \le |z(\nu,k+\beta') - z(\nu,k)|
\]
for any $\beta' \in \zahl\setminus\set{0}$ with $\beta'\ge -\nu-k$.
We call 
$\beta=\beta(\nu,k) = \beta(\nu+k,0)$ 
a nearest neighbor parastichy number of $z(\nu,k)$, which
is a function (multimap) of $\nu+k$. 
The nearest neighbor graph $\NNG(S(\alpha,\theta,\nu)) = (V_\NNG,E_\NNG)$
is a subgraph of $\DT(S(\alpha,\theta,\nu))$
with the vertex set $V_\NNG = S(\alpha,\theta,\nu)$
and the edge set
\[ E_\NNG = \set{ [z(\nu,k), z(\nu,k+\beta)] \mid k \ge -\nu, 
\beta =\beta(\nu,k)}.
\]

The following proposition shows that the nearest neighbor site to $z(\nu,0)$ follows the principal convergents of the continued fraction expansion of the divergence angle.
The proof of Proposition~\ref{40} is given in Appendix~\ref{app:prop14}.

\begin{proposition}
\label{40}
Let $\alpha=1/2$.  Assume that $\nu\ge3.16208$, $m>0$.
If $z(\nu,m)$ or $z(\nu,-m)$ is a nearest neighbor of $z(\nu,0)$,
then $a/m$ is a best approximation of $\theta$,
where $a = \floorceil{m\theta}$.
\end{proposition}

\begin{figure}
\centering
\includegraphics[width=10cm]{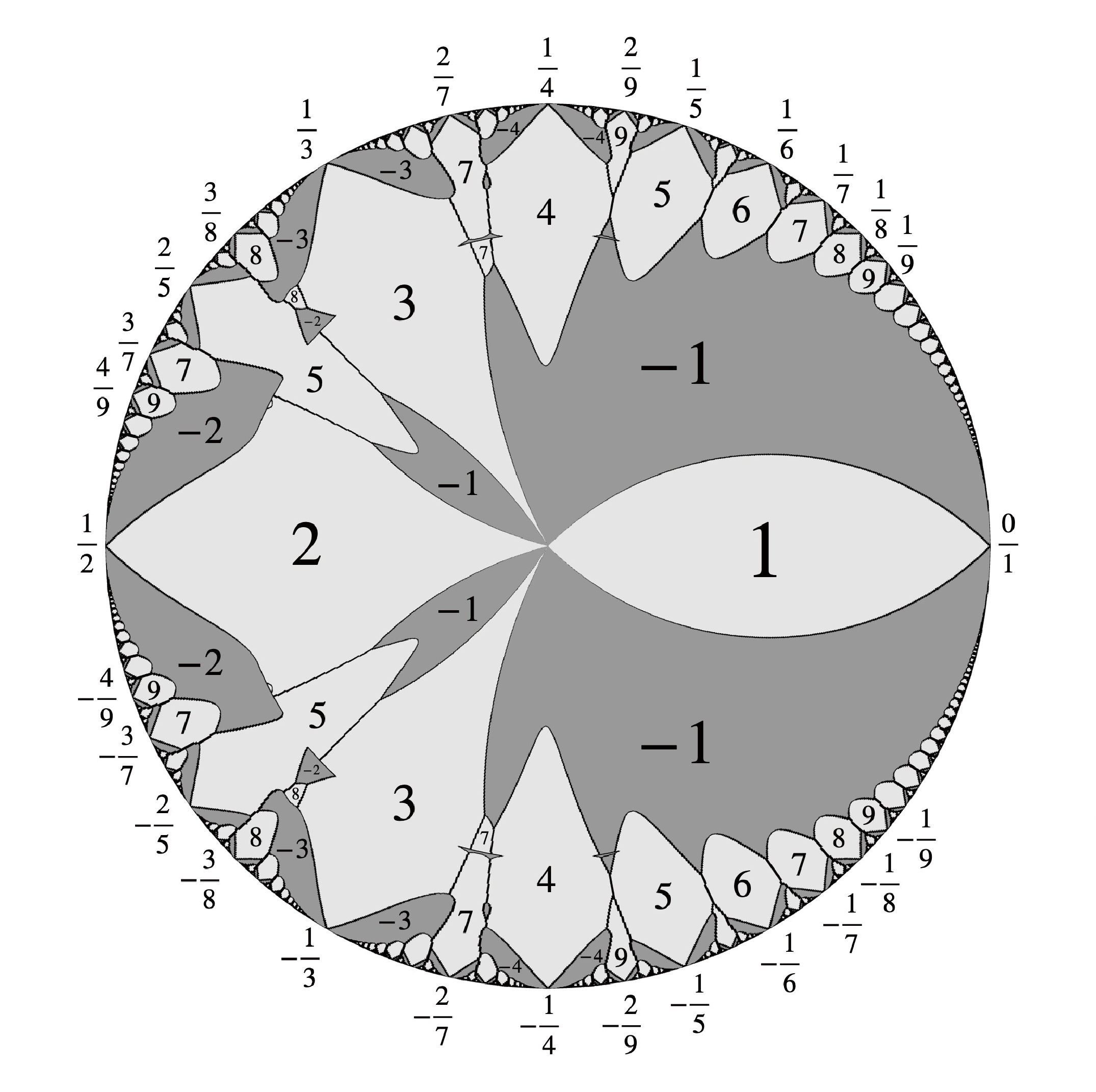}
\caption{
{A disk-shaped bifurcation diagram for the nearest neighbor parastichy number
$\beta$ of $z(\nu,0)$ in the parabolic spiral lattice.
Each point in the unit disk corresponds to
$\sqrt{(\nu-1)/\nu} \exp(-2\pi \imaginary \theta)$
for some $(\nu,\theta)$ 
with $\nu>1$ and $-1/2< \theta \le 1/2$,
which represents the relative location of $z(\nu,-1)$ from $z(\nu,0)$. 
Each rational number $p/q$ at the boundary indicates 
$\exp(2\pi \imaginary (p/q))$.
}}
\label{figure_4}
\end{figure}

{Let $\alpha=1/2$. 
The nearest neighbor parastichy number $\beta=\beta(\nu,0)$ of $z(\nu,0)$
is a function of $\nu$ and $\theta$.
This discrete-valued function is locally constant
and gives rise to a partition of the $(\nu,\theta)$ parameter space,
depicted in Figure \ref{figure_4}.
Each point in the unit disk represents the ratio
$z(\nu,-1)/z(\nu,0) = \sqrt{(\nu-1)/\nu} \exp(-2\pi \imaginary \theta)$
(the relative location of $z(\nu,-1)$ from $z(\nu,0)$) 
for some parameter $(\nu,\theta)$ 
with $\nu>1$ and $-1/2< \theta \le 1/2$,
and the partition shows the nearest neighbor parastichy number $\beta$ of $z(\nu,0)$.
}

\section{Grain boundary in the nearest neighbor graph}
 
\newcommand{\Vstart}{{\rm start}}
\newcommand{\Vend}{{\rm end}}
\newcommand{\NNGB}{{\rm NNGB}}

In this section, 
we define the grain boundary in the nearest neighbor graph of the spiral lattice $S(\alpha, \theta, \nu)$.
The grain $\NNG(m)=(V,E)$ for the nearest neighbor parastichy number $m \in \zahl$
is defined as a subgraph of $\NNG(S(\alpha,\theta,\nu))$
with the edge set
\[ E(\NNG(m)) = \set{[z(\nu,k),z(\nu,k+\beta(\nu,k))] \mid \beta(\nu,k) = m}
\]
and the vertex set
\[ V(\NNG(m)) = \Vstart(\NNG(m)) \cup \Vend(\NNG(m))
\]
where $\Vstart(\NNG(m)) = \set{z(\nu,k) \mid \beta(\nu,k) = m}$,
$\Vend(\NNG(m)) = \set{z(\nu,k+\beta(\nu,k)) \mid \beta(\nu,k)=m}$.
The grain boundary is defined by
\[ \NNGB(m) = \Vstart(\NNG(m)) \setminus \Vend(\NNG(m))
\]
as a subset of $V(\NNG(m))$.

Let $p_j/q_j$ be the convergents 
in the continued fraction expansion of $\theta$.
In a parabolic spiral lattice $\alpha=1/2$,
The distance from $z(\nu,0)$ to its nearest neighbor is
equal to $\min_j f(\nu,q_j)$ where
\[ f_k(\nu) = f(\nu,k) := |z(\nu,k)-z(\nu,0)|^2
 = 2\nu + k - 2\sqrt{\nu(\nu+k)} \cos2\pi k\theta,
\]
by Proposition~\ref{40}.

\begin{lemma}
The function $f_k(\nu)$ of $\nu$
has the minimum value 
\[ f(\mu(k),k) = | k \sin 2\pi k \theta |
\]
where
\[ \mu(k) :=
 (|{k}/{\sin2\pi k \theta}| - k)/2.
\]
\end{lemma}
\begin{proof}The function $f_k(\nu)$ 
is monotone decreasing on $\nu <\mu(k)$,
and monotone increasing on $\nu >\mu(k)$.
\end{proof}

Since $\mu(q_j) < \mu(-q_j)$,
there exist $\nu=\nu_\rc(q_j)$ such that 
$\mu(q_j) < \nu_{\rc}(q_j) < \mu(-q_j)$ and
\[  f(\nu_{\rc}(q_j), q_j) = f(\nu_{\rc}(q_j), -q_j).
\]
Let $\NNG(q_j,-q_j)$ be the union of $\NNG(q_j)$ and $\NNG(-q_j)$,
with the edge set 
\[ E(\NNG(q_j)) \cup E(\NNG(-q_j))
\]
and the vertex set $V(\NNG(q_j)) \cup V(\NNG(-q_j))$.

The golden section $\tau=(1+\sqrt{5})/2$
has convergents with Fibonacci number denominators
$q_1 = 1$, $q_2=2$, $q_3=3$, $q_4=5$, $q_5 = 8$,
 $\dots$,
which are written as
$q_j = \tau^{j+1}/\sqrt{5} +(-1)^{j}/
{(\sqrt{5}\tau^{j+1})}$.
We have 
\begin{align*}
 |q_j/
 {(2\sin2\pi q_j\tau)}|
 & \simeq |q_j/
 {(4\pi(q_j\tau-\floorceil{q_j\tau}))}|
  = q_j(\tau q_j+q_{j-1})/
  {(4\pi)}
\\
 &  \simeq {q_j^2}(\tau + 1/\tau)/
 {(4\pi)},
\\
 f(\mu(\pm q_j),q_j) 
&= |q_j \sin2\pi q_j\tau| 
\\
& \simeq |2\pi q_j (q_j\tau-\floorceil{q_j\tau})| \\
&= {2\pi q_j}/(\tau q_j + q_{j-1})
\\
&\simeq 2\pi/(\tau + 1/\tau) = 2\pi/\sqrt{5}.
\end{align*}
We have $\mu(-q_j) < \mu(q_{j+1})$, $j\ge 5$, so
there exists $\nu = \nu_{\rb}(-q_j,q_{j+1})$
such that
$\mu(-q_j) < \nu_{\rb}(-q_j,q_{j+1}) < \mu(q_{j+1})$ and
\[
    f(\nu_{\rb}(-q_j,q_{j+1}), -q_j) = f(\nu_\rb(-q_j,q_{j+1}), q_{j+1}) .
\]
Let
\[ \NNGB(-q_j,q_{j+1}) = \NNGB(-q_j) \cup \NNGB(q_{j+1}).
\]
For $j\ge6$, we have $\nu_\rc(q_j) - \nu_\rb(-q_{j-1},q_j) > q_j$,
$\nu_\rb(-q_j,q_{j+1}) - \nu_\rc(q_j) > q_j$, and
\begin{align*}
 \NNGB(q_j)
 &= \set{ z(\nu,k) \mid 0 \le \nu + k - \nu_\rb(-q_{j-1},q_j) < q_j} ,
\\
 \NNGB(-q_j)
 &= \set{ z(\nu,k) \mid - q_j < \nu + k - \nu_\rb(-q_j,q_{j+1}) \le 0}.
\end{align*}
For a spiral lattice $S(1/2,\tau,0)$,
the grain boundary in the Delaunay triangulation 
$V(\GB(\tau,q_j,q_{j+1}))$ is close to 
the grain boundary in the nearest neighbor graph
$\NNGB(-q_j,q_{j+1})$, as shown in Table~\ref{43}.

\begin{table}
\centering
\label{43}
\begin{tabular}{c|ccc}
$q_j,q_{j+1}$ & 
$\nu_\gb(q_j,q_{j+1})$ & $\nu_\rb(-q_j,q_{j+1})-q_j$
 & $\frac{\nu_\rb(-q_j,q_{j+1})-q_j}{\nu_\gb(q_j,q_{j+1})}$ \\ 
\hline
8,13  & 9.2436 & 10.9172 & 1.18105 \\
13,21 & 32.7676 & 34.7719 & 1.06117 \\
21,34 & 100.774 & 104.225 & 1.03425 \\
34,55 & 289.436 & 294.662 & 1.01806 \\
55,89 & 800.242 & 808.908 & 1.01083 \\
89,144 & 2165.17 & 2178.89  & 1.00634\\
144,233 & 5782.98 & 5805.39 & 1.00387
\end{tabular}
\caption{In the parabolic spiral lattice with the golden divergence angle, the Voronoi grain boundary is close 
to the nearest neighbor grain boundary.
}
\end{table}

\begin{figure}
\centering
\includegraphics[width=12cm]{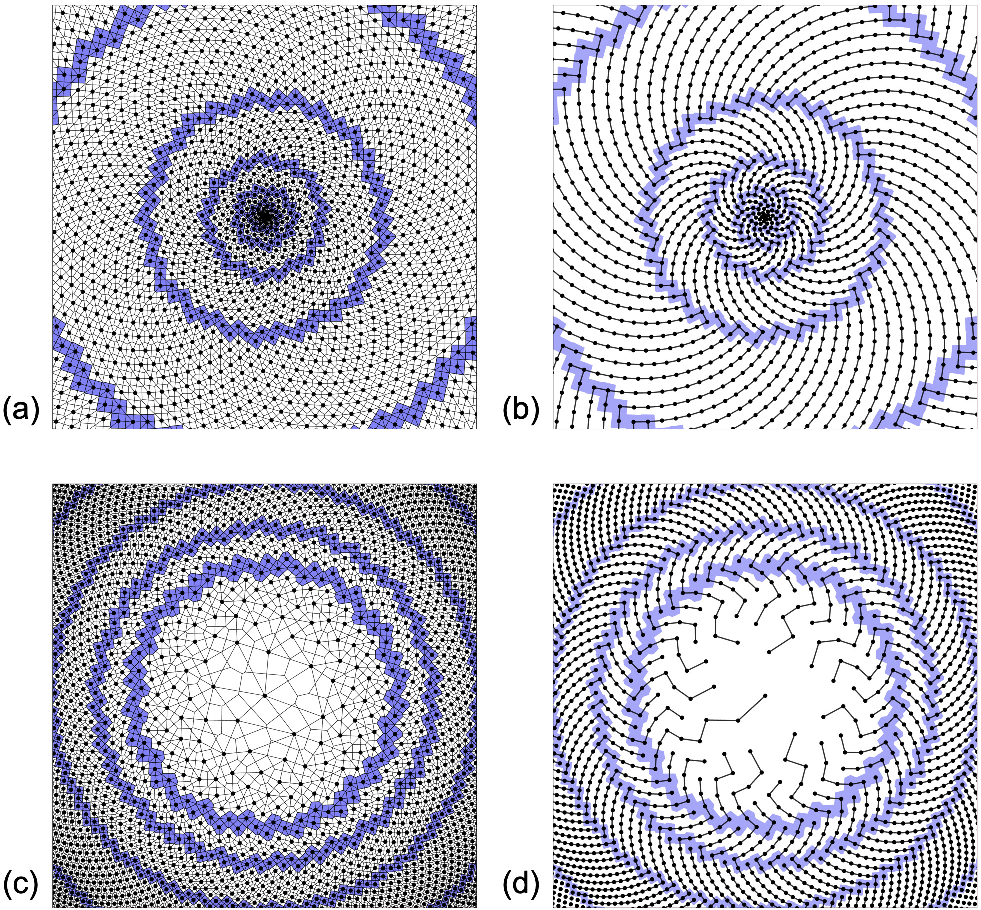}
\caption{
{(a) Voronoi tessellation and Delaunay triangulation for 
$S(3/4,\tau,0)$.
Blue cells are for the grain boundaries $\GB(\tau,q_{i+1},q_i)$,
$q_i=8,13,21,34,55$.
(b) The nearest neighbor graph for $S(3/4,\tau,0)$ 
with the Voronoi grain boundary (blue) as in (a).
The nearest neighbor parastichy numbers are all negative. 
The nearest neighbor graph is connected and has nodes.
The endpoints of $\NNG(-q_j)$ are contained
in the Voronoi grain boundary.
(c) Voronoi tessellation and Delaunay triangulation 
for $S(1/4,\tau,0)$.
Blue cells are for the grain boundaries $\GB(\tau,q_{i+1},q_i)$,
$q_i=34,55,89,144$.
(d) The nearest neighbor graph for $S(1/4,\tau,0)$
with the blue Voronoi grain boundary.
The nearest neighbor parastichy numbers are all positive.
The nearest neighbor graph has no nodes,
and each reticular line is unbounded.
The endpoints of $\NNG(q_j)$ are contained
in the Voronoi grain boundary.}
}
\label{Figure_5}
\end{figure}

If $\alpha=1/2$ and $\theta=\sqrt{3}=[1;\overline{1,2}]$,
{each connected component of the nearest neighbor graph (reticular line) 
belongs to some $\NNG(q_j,-q_j)$, 
but its boundary differs significantly from
the Voronoi grain boundary (Figures \ref{Figure_1}(c) and (d)).}
If $\alpha=3/4$, the nearet neighbor parastichies $\beta(\nu,k)$ 
are all 
{negative}.
The nearest neighbor graph is connected and has nodes.
The endpoints of $\NNG(-q_j)$ are contained
in the Voronoi grain boundary  
({Figure}s \ref{Figure_5}(a) and (b)).
If $\alpha=1/4$, $\beta(\nu,k)$ are all 
{positive}, 
{The nearest neighbor graph has no nodes,
and each connected component (reticular line) is unbounded.
The endpoints of $\NNG(q_j)$ are contained
in the Voronoi grain boundary (Figures \ref{Figure_5}(c) and (d)).}

\section{Conclusion}
In this study, we mathematically discussed grain boundaries defined in two geometric models of the Voronoi tessellation and the nearest neighbor graph of the parabolic spiral lattice, 
which was proposed as an ideal point configuration in spiral phyllotaxis. 
As a fundamental property of discussing geometric models,
it was shown that parastichy numbers are closely related to the number-theoretic properties of the divergence angle $\theta$.
Furthermore, the parastichy fraction pairs defined in the Voronoi tessellations form Farey pairs, and the parastichy transition is regular in the sense of the Farey sum. 
As one of the main results in this paper, we gave a rigorous derivation of Richards formula 
in the Voronoi tessellations of the Archimedean spiral lattice with a general radial exponent $\alpha>0$. 
By using Richards formula, we showed that the shape of the Delaunay quadrilaterals converges to rectangles when $\theta$ is badly approximable. 
Moreover, when $\theta$ is a quadratic irrational, the kinds of limit shapes of the Delaunay quadrilateral are finite.
In particular, when $\theta$ is an irrational number, which is equivalent to the golden ratio $\tau$, 
the shape of the Delaunay quadrilateral converges to a square. 
Also, in the nearest neighbor graph of the parabolic spiral lattice, each reticular line belongs to the union of a single pair of grains, 
denoted by $\text{NNG}(q_j) \cup \text{NNG}(-q_j)$, provided it is sufficiently far from the origin. 
When $\theta = \tau$, the nearest neighbor grain boundary closely approximates the Voronoi grain boundary. 
However, when $\theta = \sqrt{3}$ with intermediate convergents of the regular continued fraction expansion, 
the nearest neighbor grain boundary may differ from the Voronoi grain boundary. 
Moreover, for the general radial exponent $\alpha$, 
when $\alpha$ is sufficiently small, 
the nearest neighbor parastichy numbers are all positive, and the nearest neighbor graph possesses unbounded connected components. 
Conversely, when $\alpha$ is sufficiently large, 
the nearest neighbor parastichy numbers are all negative, and the nearest neighbor graph is connected.

As a future perspective for the geometric study of spiral phyllotaxis, 
it is extremely interesting to mathematically investigate how point configurations in distorted spaces relate to continued fraction approximations, 
as demonstrated by \citet{prusinkiewicz2022phyllotaxis}.
Another direction involves a class of spiral lattices that lack a constant divergence angle but remain uniformly discrete and relatively dense \citep{Marklof2020}. 
Furthermore, as extensions to the other spaces, spiral lattices on surfaces with constant Gaussian curvature \citep{Sadoc2013} 
and in higher dimensions \citep{GraiffZurita2024} present compelling avenues of investigation. 
In particular, for higher-dimensional lattices, 
we anticipate that 
geometric studies based on spiral phyllotaxis lead to 
the development of a novel theoretic framework for multidimensional continued fractions and rational approximations.

\section*{Acknowledgement} 
We would like to thank Keigo Shibuya for helping us compute the nearest neighbor graphs.
This work was supported by JSPS KAKENHI Grant Numbers JP22K03426, JP24K06838.

\section*{Author Contributions} 
TS and YY designed the study.
TS and YY proved theorems.
TS drew the figures.
TS and YY wrote the paper.

\section*{Conflict of Interest} 
{The authors declare none.}

\section*{Data and Coding Availability Statement}

{Data supporting this research will be made available on request.}

\clearpage
\appendix
\numberwithin{theorem}{section}
\numberwithin{equation}{section}
\numberwithin{figure}{section}

\section{Proof of Proposition~\ref{31}}
\label{app:prop5}
Before proving Proposition~\ref{31}, we prepare the following lemma:
\begin{lemma}
\label{app:polar-convexity}
Let $0 < \rho < 1$.  
The disk $D = \set{w \in \cx \mid |w - 1| \le \rho}$ 
is convex in the polar coordinates if $\alpha\ge1$ or 
$\rho \le \rho(\alpha)$, where 
\[
\rho(\alpha)= 3\sqrt{3}\alpha (2+9\alpha^2+2(1+3\alpha^2)^{3/2})^{-1/2}.
\] 
\end{lemma}
\begin{proof}
Let $w = \varphi(r,\theta) := r^\alpha \exp(2\pi \rmi \theta)$. 
The boundary circle 
$\partial D$ is written by the equation 
$(r^\alpha\cos\theta - 1)^2 + (r^\alpha\sin\theta)^2 = \rho^2$.
$\varphi^{-1}(\partial D)$ 
is the union of the graphs of the functions
$r= r_j(\theta)$, $j=1,2$,
where
\begin{equation}
r_j(\theta) = \left( \cos\theta
   + (-1)^{j-1} \sqrt{\rho^2 - \sin^2\theta} \right)^{1/\alpha}
\label{app:polar-radius}
\end{equation}
for $|\theta| \le \arcsin \rho$.
We have
\[
\frac{\partial^2}{\partial\theta^2} r_j
  = \frac{(-1)^j \alpha \rho^2\cos\theta 
    + \sin^2\theta \sqrt{\rho^2- \sin^2\theta}}
    {\alpha^{2} (\rho^2-\sin^2\theta)^{3/2}}  r_j,
\]
$j=1,2$.
It is clear that $\partial^2 r_2/ \partial\theta^2 > 0$.
In order to obtain the inequality $\partial^2 r_1/ \partial\theta^2 < 0$,
let us consider the function 
\[ f(x) = \alpha^2 \rho^4(1-x^2) - x^4(\rho^2 - x^2)
\]
for $|x| \le \rho$.
If $\alpha\ge1$, then we have $f(x)>0$ 
for $|x| < \rho$, 
so $\partial^2 r_1/ \partial\theta^2 < 0$ for $|\sin\theta| < \rho$.
If $\alpha<1$, $f(x)$ has the minimum 
\[ f(x_0)
 = (\alpha^2 - (2+9\alpha^2 + 2(1+3\alpha^2)^{3/2})\rho^2/27)\rho^4
\] 
at $x_0 = (1+\sqrt{1+3\alpha^2})^{1/2}\rho/\sqrt{3}$.
We have 
$\rho \le \rho(\alpha)$
$\Leftrightarrow$
$f(x_0)\ge0$
$\Leftrightarrow$
($f(x)>0$ if $|x| < \rho$ and $|x|\neq|x_0|$)
$\Leftrightarrow$
($\partial^2 r_1/ \partial\theta^2 < 0$ 
 if $|\sin\theta| < \rho$ and $|\sin\theta|\neq|x_0|$).
\end{proof}

\begin{figure}
\centering
\includegraphics[width=8cm]{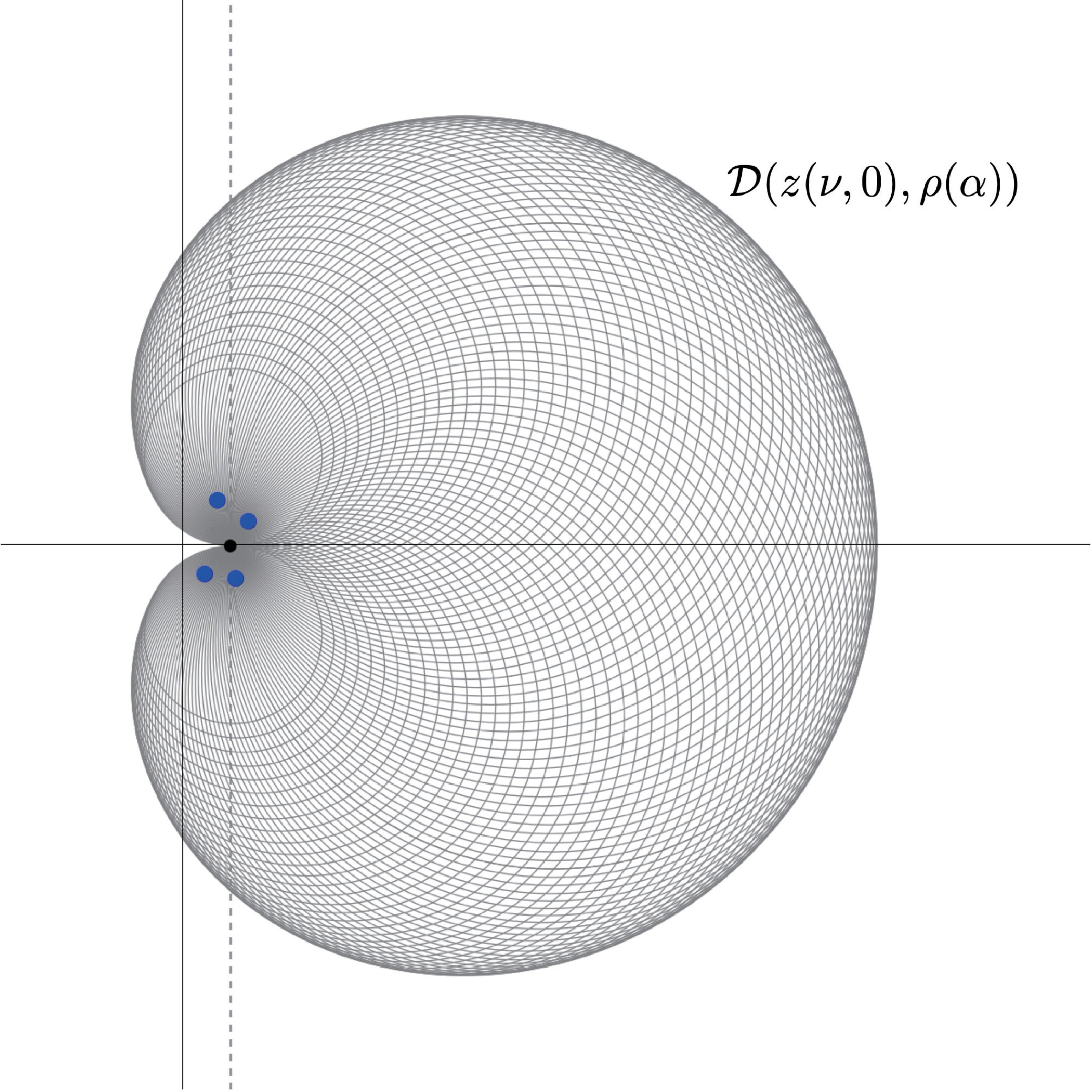}
\caption{
{The family $\calD$ of disks $D(c, \rho(\alpha))$ 
in the proof of Proposition~\ref{31}\
for $\theta = 2 - \tau \in (1/3, 2/5]$. 
A black site indicates $z(\nu, 0)$.
Any gray disk $D(c, \rho(\alpha))$ 
contains at least one of the four blue points $z(\nu,3), z(\nu,-3), z(\nu,3k_0-1), z(\nu,3k_0+2)$.
}
}
\label{app:fig-polar-disks}
\end{figure}

\begin{proof}[Proof of Proposition~\ref{31}]
Lemma~\ref{app:polar-convexity} implies that a parastichy pair is a Farey pair
if $\alpha\ge1$.
If $0 < \alpha < 1$, then additional investigation is required.  
Let 
\[ 
\calD(w,\rho(\alpha)) = 
\left\{ 
D(c,\rho(\alpha)) 
 \mid 
 \frac{|w-c|}{|c|} = \rho(\alpha) , 
-\frac{\pi}{2} < \Arg\left(\frac{c-w}{w}\right) < \frac{\pi}{2}
\right\}
\]
be a family of disks 
$D(c,\rho(\alpha))=\set{w\mid |w-c|/|c| \le \rho(\alpha)}$, 
which is convex in polar coordinates and has $w$ on the boundaries of the `lower' side
(See Figure \ref{app:fig-polar-disks}). 

If $0 < \theta \le 1/4$, then $\nu_0 = 1/\theta$.
Let $k_0 = \floor{1/\theta}$, so
\[ 
1 -\theta < k_0 \theta \le 1,
\quad 1 < (1+k_0)\theta \le 1+ \theta,
\quad
|\theta| \le 1/4.
\] 
Then we have $D^\circ \cap \set{z(\nu,1), z(\nu,-1), z(\nu,k_0), z(\nu,k_0+1)} \neq \emptyset$
for any $D \in \calD(z(\nu,0), \rho(\alpha))$.

If $1/4 \le \theta < 1/3$, then
$\nu_0 = 1/(1-3\theta)$.
Let $k_0 = \floor{(1-2\theta)/(1-3\theta)}$, so
\[ 
k_0 - 1 \le (3k_0-2)\theta < k_0 -1 + |1-3\theta|,
\quad 
 k_0 - |1-3\theta| < (3k_0+1)\theta < k_0,
\quad 
|1-3\theta| \le 1/4.
\]
Then $D^\circ \cap \set{z(\nu,3), z(\nu,-3), z(\nu,3k_0-2), z(\nu,3k_0+1)} \neq \emptyset$ 
for $D \in \calD(z_\nu, \rho(\alpha))$.

If $1/3 < \theta \le 2/5$, then $\nu_0 = 1/(3\theta-1)$.
Let $k_0 = \floor{\theta/(3\theta-1)}$, so
\[ 
k_0 -|3\theta-1| < (3k_0-1)\theta \le k_0,
\quad
 k_0 +1 < (3k_0+2)\theta < k_0 + 1 + |3\theta-1|,
\quad
|1-3\theta| \le 1/5.
\]
We have $D^\circ \cap \set{z(\nu,3), z(\nu,-3), z(\nu,3k_0-1), z(\nu,3k_0+2)} \neq \emptyset$
for $D \in \calD(z_\nu, \rho(\alpha))$.

If $2/5 \le \theta < 1/2$, then $\nu_0 = 1/(1-2\theta)$.
Let $k_0 = \floor{(1-\theta)/(1-2\theta)}$, so
\[ 
k_0 -1  \le (2k_0-1)\theta < k_0 - 1 + |1-2\theta|,
\quad
k_0  - |1-2\theta| < (2k_0+1)\theta < k_0,
\quad 
|1-2\theta| \le 1/5.
\]
We have
{
$D^\circ \cap \set{z(\nu, 2), z(\nu,-2), z(\nu, 2k_0-1), z(\nu, 2k_0+1)} \neq \emptyset$
} 
for $D \in \calD(z_\nu, \rho(\alpha))$.

The cases $1/2 < \theta < 2/3$ and $2/3 < \theta < 1$ are shown in a similar way.
\end{proof}

\begin{figure}
\centering
\includegraphics[width=10cm]{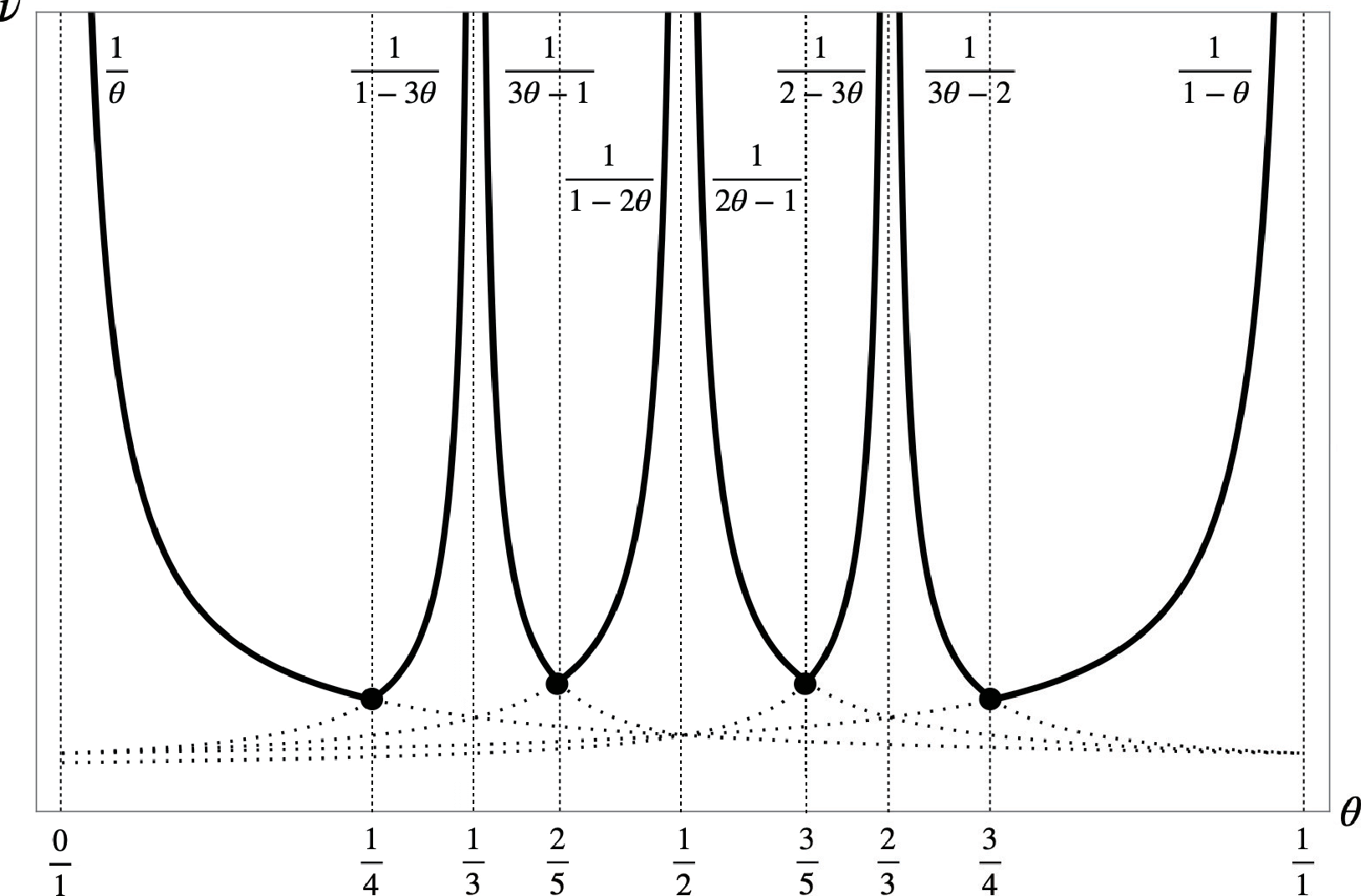}
\caption{
The functions $\nu_0$ of Equation (\ref{29}) of the main text.
}
\label{app:fig-nu0}
\end{figure}

Figure \ref{app:fig-nu0} shows the functions $\nu_0$ of Equation (\ref{29}) of the main text.

\section{Proof of Proposition~\ref{40}}
\label{app:prop14}

Suppose that $0 < m\theta -a \le 1/2$,
and that $a/m$ is not a best approximation to $\theta$.
Then there exists $b/n$ with $n\le m$ 
such that $|m\theta -a| > |n\theta-b|$.
It is easy to see that 
\[ |z(\nu,m) - z(\nu,0)| > |z(\nu,n) - z(\nu,0)|,
\]
so $z(\nu,m)$ is not a nearest neighbor of $z(\nu,0)$.

\begin{figure}
\centering
\includegraphics[width=14cm]{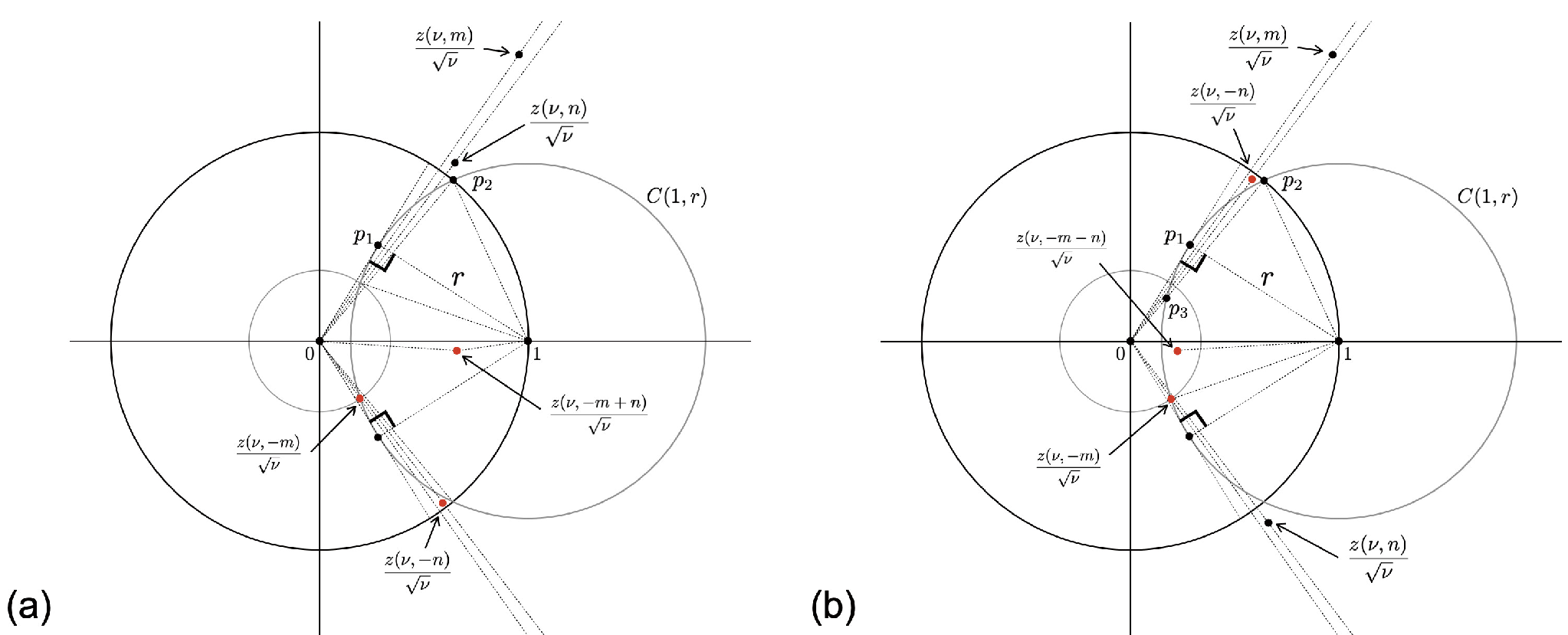}
\caption{
{Schematic diagrams for the proof of Proposition \ref{40}.
(a) The case of $0 < n\theta - b < m\theta - a$.
(b) The case of $n\theta - b < 0 < m\theta - a$.
}
}
\label{app:fig-nearest-neighbor}
\end{figure}

We will show that
$z(\nu,-m)$ is not a nearest neighbor of $z(\nu,0)$.
Suppose that 
$z(\nu,-n)$ is not nearer than $z(\nu,-m)$ to $z(\nu,0)$,
so 
\[ 
|z(\nu,-m)- \sqrt{\nu}| \le |z(\nu,-n)-\sqrt{\nu}|.
\]
Let $r := |z(\nu,-m)/\sqrt{\nu} - 1|$,
$\phi_1 := (\arcsin r)/
{(2\pi)} < 1/4$ and
$p_1 :=  e^{2\pi\rmi\phi_1} \cos2\pi\phi_1$.
{See Figure \ref{app:fig-nearest-neighbor} for a schematic diagram of the following discussions.}

\begin{lemma}
$m\theta-a < \phi_1$.
\end{lemma}
\begin{proof}
We have $|p_1 - 1|=r$, so $p_1$ and $z(\nu,-m)/\sqrt{\nu}$ lie
on the same circle $C(1,r) = \set{w \mid |w-1|=r}$.
The line segment $[0,p_1]$ is perpendicular to $[1,p_1]$,
so $[0,p_1]$ is tangent to $C(1,r)$ at $p_1$.
\end{proof}

Let $\phi_2 = (\arcsin(r/2))/\pi < 1/6$
and $p_2 = e^{2\pi\rmi \phi_2} \in C(1,r)$.
We have 
\[ 
2\phi_1 /3 < \phi_2 < |n\theta - b| < m\theta-a \le \phi_1.
\]

\begin{lemma}
\label{app:lemma-nearest-neighbor}
If $0 < n\theta - b < m\theta - a$,
then $z(\nu,-m)$ is not a nearest neighbor of $z(\nu,0)$.
\end{lemma}
\begin{proof}
It can be seen that
$|\arg(z(\nu,-(m-n)))| < 2\pi\phi_1 /3$
and $|z(\nu,-(m-n))| = \sqrt{\nu-(m-n)} > \sqrt{\nu-m} = |z(\nu,-m)|$,
so 
$|z(\nu,-(m-n)) -\sqrt{\nu}| < |z(\nu,-m) - \sqrt{\nu}|$.
\end{proof}

Suppose that $m\theta-a > 0 > n\theta-b$.
Lemma~\ref{app:lemma-nearest-neighbor} implies that $a/m$ is a one-sided best approximation 
to $\theta$.
We may assume that $|n\theta-b|$ is minimum,
in the sense that
$|n\theta-b| \le |n'\theta-b'|$ for any $b'/n'$ with $n'\le m$.
This implies that $[a/m,b/n]$ is a Farey interval.

Case 1. Suppose that $m+n\ge12$.
Let $p_3 = e^{2\pi\rmi\phi_2} (-1+2\cos2\pi\phi_2) \in C(1,r)$.
Lemma~\ref{42} implies that
\[ \phi_2 \le |n\theta-b| \le 1/(m+n) \le 1 / 12.
\]
By using
${1-n/\nu} = |z(\nu,-n)/\sqrt{\nu}|^2  \ge (\cos2\pi\phi_1)^2$
and
${1-m/\nu} = |z(\nu,-m)/\sqrt{\nu}|^2 \ge (2\cos2\pi\phi_2 - 1)^2$,
we obtain
\begin{align*}
\sqrt{1-(m+n)/\nu} 
&\ge \sqrt{(\cos2\pi\phi_1)^2 + (2\cos2\pi\phi_2-1)^2  -1}
\\
&= \sqrt{(2\cos2\pi\phi_2-1)^2 -(2\sin\pi\phi_2)^2}
\\
& \ge 1-70\phi_2^2,
\end{align*}
and
\[ |(m+n)\theta-(a+b)| \le \phi_1-\phi_2 
 = \arcsin(2\sin\pi\phi_2)/
 {(2\pi)} - \phi_2 
 \le 6 \phi_2^3 
\] 
for $0\le \phi_2 \le 1/12$.
Therefore we have
\[ |z(\nu,-m-n)/\sqrt{\nu} - 1| 
  < |(1-70\phi_2^2)e^{12\pi\rmi \phi_2^3} - 1| < r,
\]
which implies that
$z(\nu,-m-n)$ is nearer than $z(\nu,-m)$ to $z(\nu,0)$.

Case 2. Suppose that $5 \le m+n \le 11$.
We consider the cases $\theta \in [a/m,b/n]=[1/4,0/1]$,
$[1/5,0/1]$, $[1/3,1/2]$, 
$[1/6,0/1]$, $[2/5,1/2]$, $[1/4,1/3]$,
$[1/7,0/1]$, $[2/5,1/3]$,
$[1/8,0/1]$, $[3/7,1/2]$, $[1/5,1/4]$,
$[1/9,0/1]$, $[2/7,1/3]$,
$[1/10,0/1]$, $[4/9,1/2]$, $[3/8,1/3]$, $[2/7,1/4]$, $[1/6,1/5]$.
In each case, it can be seen that
either $a/m$ is a best approximation to $\theta$ 
(that is, $\theta \in [a/m,(a+b)/(m+n)]$),
or $z(\nu,-m)$ is farther
from $z(\nu,0)=\sqrt{\nu}$ than $z(\nu,-n)$ or $z(\nu,m+n)$.

Case 3. Suppose that $3 \le m+n \le 4$.
We consider the cases $\theta \in [a/m,b/n]=[1/2,0/1], [1/3,0/1]$.
When $\theta=0.277028$ and $\nu=2.30698$,
the three points
$z(\nu,-2)$, $z(\nu,-1)$, $z(\nu,3)$ are equidistant from
$z(\nu,0)$.
For $\nu>2.30698$ and $\theta \in [1/2,0/1]$, 
either $a/m=1/2$ is a best approximation to $\theta$,
or $z(\nu,-2)$ is farther from $z(\nu,0)$
than $z(\nu,-1)$ or $z(\nu,3)$.
When $\theta=0.215343$ and $\nu=3.16208$,
the three points
$z(\nu,-3)$, $z(\nu,-1)$, $z(\nu,4)$ are equidistant from
$z(\nu,0)$.
For $\nu>3.16208$ and $\theta \in [1/3,0/1]$, 
either $a/m=1/3$ is a best approximation to $\theta$,
or $z(\nu,-3)$ is farther from $z(\nu,0)$
than $z(\nu,-1)$ or $z(\nu,4)$.
This completes the proof of Proposition~\ref{40}.

\clearpage

\bibliographystyle{plainnat}
\bibliography{grain16}

@book{Aigner2013,
  author = {Aigner, M.},
  title = {Markov's theorem and 100 years of the uniqueness conjecture},
  publisher = {Springer},
  address = {Berlin, Heidelberg},
  year = {2013},
  doi = {https://doi.org/10.1007/978-3-319-00888-2}
}

@article{Akiyama2020,
  author = {Akiyama, S.},
  title = {Spiral {Delone} sets and three distance theorem},
  journal = {Nonlinearity},
  volume = {33},
  pages = {2533--2549},
  year = {2020},
  doi = {https://doi.org/10.1088/1361-6544/ab74ad}
}

@article{Aurenhammer1991,
  author = {Aurenhammer, F.},
  title = {Voronoi diagrams: A survey of a fundamental geometric data structure},
  journal = {ACM Computing Surveys},
  volume = {23},
  pages = {345--405},
  year = {1991},
  doi = {https://doi.org/10.1145/116873.116880}
}

@article{Barrlund1999,
  author = {Barrlund, A.},
  title = {The p-relative distance is a metric},
  journal = {SIAM Journal on Matrix Analysis and Applications},
  volume = {21},
  number = {2},
  pages = {699--702},
  year = {1999},
  doi = {https://doi.org/10.1137/S0895479898340883}
}

@article{Bravais1837,
  author = {Bravais, L. and Bravais, A.},
  title = {Essai sur la disposition des feuilles curvisériées},
  journal = {Annales des Sciences Naturelles Botanique},
  volume = {7},
  pages = {42--110, 193--221, 291--348; 8, 11--42},
  year = {1837}
}

@book{Cheng2012,
  author = {Cheng, S.-W. and Dey, T. K. and Shewchuk, J.},
  title = {Delaunay mesh generation},
  publisher = {Chapman \& Hall},
  address = {London},
  year = {2012},
  doi ={https://doi.org/10.1201/b12987}
}

@book{church1904relation,
  title={On the relation of phyllotaxis to mechanical laws},
  author={Church, A. H.},
  volume={1},
  year={1904},
  publisher={Williams \& Norgate},
  doi = {https://doi.org/10.5962/bhl.title.57125}
}

@article{Eppstein1997,
  author = {Eppstein, D. and Paterson, M. S. and Yao, F. F.},
  title = {On Nearest-Neighbor Graphs},
  journal = {Discrete \& Computational Geometry},
  volume = {17},
  number = {3},
  pages = {263--282},
  year = {1997},
  doi = {https://doi.org/10.1007/PL00009293}
}

@article{GraiffZurita2024,
  author = {Graiff Zurita, S. E. and Oishi-Tomiyasu, R.},
  title = {Packing Theory Derived from Phyllotaxis and Products of Linear Forms},
  journal = {Constructive Approximation},
  volume = {60},
  pages = {515--545},
  year = {2024},
  doi = {https://doi.org/10.1007/s00365-024-09691-3},
}

@book{Hardy2008,
  author = {Hardy, G. H. and Wright, E. M.},
  title = {An Introduction to the Theory of Numbers},
  edition = {6th},
  publisher = {Oxford University Press},
  address = {Oxford},
  year = {2008}, 
  doi = {https://doi.org/10.1017/S0025557200007464}
}

@article{Hotton2006,
  author = {Hotton, S. and Johnson, V. and Wilbarger, J. and Zwieniecki, K. and Atela, P. and Gole, C. and Dumais, J.},
  title = {The possible and the actual in phyllotaxis: bridging the gap between empirical observations and iterative models},
  journal = {Journal of Plant Growth Regulation},
  volume = {25},
  pages = {313--323},
  year = {2006},
  doi = {https://doi.org/10.1007/s00344-006-0067-9}
}

@book{Jean1994,
  author = {Jean, R.~V.},
  title = {Phyllotaxis: A Systemic Study in Plant Morphogenesis},
  publisher = {Cambridge University Press},
  address = {Cambridge},
  year = {1994},
  doi = {https://doi.org/10.2307/3620133}
}

@book{Khinchin1964,
  author = {Khinchin, A. Y.},
  title = {Continued fractions},
  publisher = {University of Chicago Press},
  address = {Chicago},
  year = {1964},
  doi = {https://doi.org/10.1017/S0025557200053328}
}

@book{LeVeque1977,
  author = {LeVeque, W. J.},
  title = {Fundamentals of number theory},
  publisher = {Dover},
  address = {New York},
  year = {1977}
}

@article{Marklof2020,
  author = {Marklof, J.},
  title = {Delone Sets Generated by Square Roots},
  journal = {The American Mathematical Monthly},
  volume = {127},
  number = {9},
  pages = {836--840},
  year = {2020},
  doi = {https://doi.org/10.1080/00029890.2020.1811003}
}

@article{prusinkiewicz2022phyllotaxis,
  author = {Prusinkiewicz, P. and Zhang, T. and Owens, A. and Cieslak, M. and Elomaa, P.},
  title = {Phyllotaxis without symmetry: what can we learn from flower heads?},
  journal = {Journal of Experimental Botany},
  volume = {73},
  number = {11},
  pages = {3319--3333},
  year = {2022},
  doi = {https://doi.org/10.1093/jxb/erac101}
}

@incollection{Richards1948,
  author = {Richards, F. J.},
  title = {The geometry of phyllotaxis and its origin},
  booktitle = {Symposia of the Society for Experimental Biology},
  volume = {2},
  publisher = {Cambridge University Press},
  address = {Cambridge},
  pages = {217--245},
  year = {1948}
}

@article{Richards1951,
  author = {Richards, F. J.},
  title = {Phyllotaxis: Its quantitative expression and relation to growth in the apex},
  journal = {Philosophical Transactions of the Royal Society of London. Series B, Biological Sciences},
  volume = {235},
  number = {629},
  pages = {509--564},
  year = {1951},
  doi = {https://doi.org/10.1098/rstb.1951.0007}
}

@article{Rivier1984,
  author = {Rivier, N. and Occelli, R. and Pantaloni, J. and Lissowski, A.},
  title = {Structure of B\'enard convection cells, phyllotaxis and crystallography in cylindrical symmetry},
  journal = {Journal de Physique},
  volume = {45},
  pages = {49--63},
  year = {1984},
  doi = {https://doi.org/10.1051/jphys:0198400450104900}
}

@article{Rothen1989I,
  author = {Rothen, F. and Koch, A.-J.},
  title = {Phyllotaxis, or the properties of spiral lattice. {I.} Shape invariance under compression},
  journal = {Journal de Physique},
  volume = {50},
  pages = {633--657},
  year = {1989},
  doi = {https://doi.org/10.1051/jphys:01989005006063300}
}

@article{Rothen1989II,
  author = {Rothen, F. and Koch, A.-J.},
  title = {Phyllotaxis or the properties of spiral lattices. {II.} Packing of circles along logarithmic spirals},
  journal = {Journal de Physique France},
  volume = {50},
  pages = {1603--1621},
  year = {1989},
  doi = {https://doi.org/10.1051/jphys:0198900500130160300}
}

@article{Sadoc2012,
  author = {Sadoc, J.-F. and Rivier, N. and Charvolin, J.},
  title = {Phyllotaxis: a non-conventional crystalline solution to packing efficiency in situations with radial symmetry},
  journal = {Acta Crystallographica Section A},
  volume = {68},
  pages = {470--483},
  year = {2012},
  doi = {https://doi.org/10.1107/S0108767312018910}
}

@article{Sadoc2013,
  author = {Sadoc, J. F. and Charvolin, J. and Rivier, N.},
  title = {Phyllotaxis on surfaces of constant Gaussian curvature},
  journal = {Journal of Physics A: Mathematical and Theoretical},
  volume = {46},
  pages = {295202},
  year = {2013},
  doi = {https://doi.org/10.1088/1751-8113/46/29/295202}
}

@article{Smith2006,
  author = {Smith, R. S. and Guyomarc'h, S. and Mandel, T. and Reinhardt, D. and Kuhlemeier, C. and Prusinkiewicz, P.},
  title = {A plausible model of phyllotaxis},
  journal = {Proceedings of the National Academy of Sciences},
  volume = {103},
  pages = {1301--1306},
  year = {2006},
  doi = {https://doi.org/10.1073/pnas.0510457103}
}

@article{Sushida2017_DGD,
  author = {Sushida, T. and Yamagishi, Y.},
  title = {Geometrical study of phyllotactic patterns by {Bernoulli} spiral lattices},
  journal = {Development, Growth \& Differentiation},
  volume = {59},
  number = {5},
  pages = {379--387},
  year = {2017},
  doi = {https://doi.org/10.1111/dgd.12378}
}

@article{Tevet2025,
  author = {Tevet, Y.~A.},
  title = {Chabauty limits of {Fermat} spirals},
  journal = {Combinatorics and Number Theory},
  volume = {14},
  number = {3--4},
  pages = {239--249},
  year = {2025},
  doi = {https://doi.org/10.2140/cnt.2025.14.239}
}

@article{Uezono2023,
  author = {Uezono, T. and Sushida, T. and Yamagishi, Y.},
  title = {Voronoi tiling and circle packing on spiral lattices with rotational symmetry},
  journal = {Japan Journal of Industrial and Applied Mathematics},
  volume = {40},
  number = {2},
  pages = {709--736},
  year = {2023},
  doi = {https://doi.org/10.1007/s13160-022-00552-9},
}

@book{vanIterson1907,
  author = {van Iterson, G.},
  title = {Mathematische und Mikroskopisch-Anatomische Studien über Blattstellungen nebst Betrachtungen über den Schalenbau der Miliolinen},
  publisher = {Verlag von Gustav Fischer},
  address = {Jena},
  year = {1907},
  doi = {https://doi.org/10.5962/bhl.title.8287}
}

@article{Vogel1979,
  author = {Vogel, H.},
  title = {A better way to construct the sunflower head},
  journal = {Mathematical Biosciences},
  volume = {44},
  pages = {179--189},
  year = {1979},
  doi = {https://doi.org/10.1016/0025-5564(79)90080-4}
}

@article{Yamagishi2015,
  author = {Yamagishi, Y. and Sushida, T. and Hizume, A.},
  title = {Voronoi spiral tilings},
  journal = {Nonlinearity},
  volume = {28},
  number = {4},
  pages = {1077--1102},
  year = {2015},
  doi = {https://doi.org/10.1088/0951-7715/28/4/1077}
}

@article{Yamagishi2017,
  author = {Yamagishi, Y. and Sushida, T.},
  title = {Spiral disk packings},
  journal = {Physica D},
  volume = {345},
  pages = {1--10},
  year = {2017},
  doi = {https://doi.org/10.1016/j.physd.2016.12.003}
}

@article{Yamagishi2018,
  author = {Yamagishi, Y. and Sushida, T.},
  title = {Archimedean {Voronoi} spiral tilings},
  journal = {Journal of Physics A: Mathematical and Theoretical},
  volume = {51},
  number = {045203},
  pages = {30},
  year = {2018},
  doi = {https://doi.org/10.1088/1751-8121/aa9ada}
}

@article{Yamagishi2021,
  author = {Yamagishi, Y. and Sushida, T. and Sadoc, J.-F.},
  title = {Area convergence of {Voronoi} cells on spiral lattices},
  journal = {Nonlinearity},
  volume = {34},
  pages = {3163--3183},
  year = {2021},
  doi = {https://doi.org/10.1088/1361-6544/abe733}
}

@article{zhang2021phyllotactic,
  author = {Zhang, T. and Cieslak, M. and Owens, A. and Wang, F. and Broholm, S. K. and Teeri, T. H. and Elomaa, P. and Prusinkiewicz, P.},
  title = {Phyllotactic patterning of gerbera flower heads},
  journal = {Proceedings of the National Academy of Sciences},
  volume = {118},
  number = {16},
  pages = {e2016304118},
  year = {2021},
  doi = {https://doi.org/10.1073/pnas.2016304118}
}

\end{document}